\documentclass[11pt]{article}
\usepackage[T1]{fontenc}
\usepackage[a4paper,margin=1in]{geometry}
\usepackage{amsmath,amssymb,amsthm,mathtools,microtype,longtable,array}
\usepackage[hidelinks]{hyperref}
\numberwithin{equation}{section}
\newtheorem{theorem}{Theorem}[section]
\newtheorem{proposition}[theorem]{Proposition}
\newtheorem{lemma}[theorem]{Lemma}
\newtheorem{claim}[theorem]{Claim}
\newtheorem{corollary}[theorem]{Corollary}
\theoremstyle{remark}
\newtheorem{remark}[theorem]{Remark}
\allowdisplaybreaks[2]
\title{\bfseries Sharp Sobolev trace inequalities on the unit ball under moment constraints}
\author{Yimei Li}
\hypersetup{pdfauthor={Yimei Li}}
\date{}
\begin{document}
\maketitle
\begin{abstract}
Let $1<p<n$ and $q=p(n-1)/(n-p)$. We consider functions $u\in W^{1,p}(B^n)$ whose trace $f$ satisfies
\[
\int_{\mathbb S^{n-1}} H|f|^q\,dS=0
\]
whenever $H$ is a polynomial of degree at most $\ell$ with zero mean over $\mathbb S^{n-1}$.
 We determine all powers $\theta>0$ for which
\[
 \|f\|_q^\theta
 \le \bigl(N^{1/q-1/p}K(n,p)\bigr)^\theta
      \|\nabla u\|_{L^p(B^n)}^\theta+C\|f\|_p^\theta
\]
holds with $C$ independent of $u$. Here $K(n,p)$ is the sharp trace
constant on the half-space, and $N=2,n+1,2n$ for $\ell=1,2,3$, respectively.
When $n=2$, we take $N=\ell+1$ for every integer $\ell\ge1$.
For each $\theta>0$, the displayed gradient coefficient is the infimum
of all admissible coefficients of $\|\nabla u\|_{L^p(B^n)}^\theta$.
This infimum is attained for exactly the powers found by Jiang, Shu and
Wang~\cite{JSW} for the unconstrained trace inequality on manifolds with
boundary. In particular, the inequality holds with $\theta=p$ if and only
if $p\le2$ or $p>(n+1)/2$.
\end{abstract}



\section{Introduction}\label{sec:intro}

Let $n\ge2$ and $1<p<n$. For every $v\in C_c^\infty(\overline{\mathbb R^n_+})$,
the sharp Sobolev trace inequality on the half-space gives
\begin{equation}\label{half}
 \|v\|_{L^q(\partial\mathbb R^n_+)}
 \le K(n,p)\|\nabla v\|_{L^p(\mathbb R^n_+)},
 \qquad q=\frac{p(n-1)}{n-p}.
\end{equation}
Escobar~\cite{Escobar} determined the best constant $K=K(n,p)$ for $p=2$,
and Nazaret~\cite{Nazaret} determined $K$ for $1<p<n$.
On every smooth compact $n$-manifold $(M,g)$ with boundary,
Li and Zhu~\cite{LiZhu} proved the sharp
trace inequality for $p=2$, and Biezuner~\cite{Biezuner} proved an almost
sharp version for $1<p<n$. Let $\mathcal I_{n,p}$ be the set of all
$\theta>0$ for which every such $(M,g)$ admits a constant $C=C(M,g,p,\theta)<\infty$ such that
\begin{equation}\label{def:manifold}
 \|u\|_{L^q(\partial M)}^\theta\le
 K^\theta\|\nabla_g u\|_{L^p(M)}^\theta+
 C\|u\|_{L^p(\partial M)}^\theta,
 \qquad u\in W^{1,p}(M).
\end{equation}
Jiang, Shu and Wang~\cite[Theorem~1.2]{JSW} showed that
\begin{equation}\label{def:range}
 \mathcal I_{n,p}=
 \begin{cases}
 (0,p),& n\ge4,\quad p=(n+1)/2,\\
 (0,\Theta(n,p)],&\text{otherwise},
 \end{cases}
\end{equation}
where  $\Theta(n,p)$ is defined as follows. For $n\ge3$, we have
\begin{equation}\label{threshold}
	\Theta(n,p)=
	\begin{cases}
		q,&1<p\le 2-1/n,\\
		p/(p-1),&2-1/n<p<(1+\sqrt{4n-3})/2,\\
		\dfrac{p(n-p)}{p(n-p)-(p-1)^2},
		&(1+\sqrt{4n-3})/2\le p\le(n+1)/2,\\
		p,&(n+1)/2<p<n,
	\end{cases}
\end{equation}
and for $n=2$, we have
\begin{equation}\label{threshold2}
	\Theta(2,p)=
	\begin{cases}
		q,&1<p\le\sqrt2,\\
		1/(p-1),&\sqrt2<p<(1+\sqrt5)/2,\\
		p,&(1+\sqrt5)/2\le p<2.
	\end{cases}
\end{equation}

We now take $M=\overline{B^n}$, where
$B^n=\{x\in\mathbb R^n\mid |x|<1\}$ and $\mathbb S^{n-1}=\partial B^n$.
For $u\in W^{1,p}(B^n)$, write
\begin{equation}\label{def:trace}
 r=\frac pq,\qquad f=\operatorname{Tr}u,\qquad
 \|f\|_s=\|f\|_{L^s(\mathbb S^{n-1},dS)},
\end{equation}
where $dS$ denotes surface measure on $\mathbb S^{n-1}$.
Let $\ell\ge1$ be an integer and let $\mathcal P_\ell$ denote the space of
polynomials on $\mathbb R^n$ of degree at most $\ell$.
For $H\in\mathcal P_\ell$, write
\begin{equation}\label{def:spherical-mean}
 \overline H=|\mathbb S^{n-1}|^{-1}\int_{\mathbb S^{n-1}}H\,dS.
\end{equation}
We require the trace $f$ to satisfy
\begin{equation}\label{mom-zero}
 \int_{\mathbb S^{n-1}} P|f|^q\,dS=0
 \qquad\text{for every }P\in\mathcal P_\ell\text{ with }\overline P=0.
\end{equation}
Equivalently, subtracting the spherical mean of $H$ gives
\begin{equation}\label{mom}
 \int_{\mathbb S^{n-1}} H|f|^q\,dS=\overline H\,\|f\|_q^q
 \qquad(H\in\mathcal P_\ell).
\end{equation}

On $\mathbb S^{n-1}$, Hang and Wang~\cite{HW} used cubature formulas
to improve the gradient coefficient up to $\varepsilon>0$.
Frank, Jin, Wang and Xiong~\cite{FJWX} treated $\ell=1$ for $1<p<n-1$.
For $p=2$ and $n\ge4$, Zhou and Zou~\cite[Theorem~1.1]{ZZconstraints} proved
\[
 \|f\|_{2^*}^2\le N^{-2/(n-1)}S_{n-1,2}^2
 \|\nabla_{\mathbb S^{n-1}} f\|_2^2+C\|f\|_2^2,
 \qquad f\in H^1(\mathbb S^{n-1}),
\]
under \eqref{mom-zero} with $2^*=2(n-1)/(n-3)$ in place of $q$.
Here $N=2,n+1,2n$ for $\ell=1,2,3$, respectively, and $S_{n-1,2}$
is the sharp Sobolev constant on $\mathbb R^{n-1}$.
For the spherical Sobolev inequality at power $p$, Zhou and Zou also
showed that failure of the unconstrained sharp inequality implies
failure under polynomial moment constraints~\cite[Theorem~1.2]{ZZconstraints}.
We study this question for the trace and for every $\theta>0$.

On the unit ball $B^n$ with $n\ge3$ and $p=2$, Chen, Wei and
Wu~\cite[Theorem~6(ii)]{CWW} proved an almost sharp trace inequality under
higher moment constraints. For $\ell=1$ and traces $f$ satisfying \eqref{mom},
their estimate is
\begin{equation}\label{eq:CWW}
 \|f\|_q^2\le\big(2^{-1/(n-1)}K(n,2)^2+\varepsilon\big)
 \int_{B^n}|\nabla u|^2\,dx+C_\varepsilon\|f\|_2^2,
 \qquad\varepsilon>0.
\end{equation}
In earlier work~\cite[Theorem~1.1]{Li}, we proved the following inequality
under the same first-moment constraint.
\begin{equation}\label{eq:Li}
 \|f\|_q^2\le 2^{-1/(n-1)}K(n,2)^2\int_{B^n}|\nabla u|^2\,dx
 +|\mathbb S^{n-1}|^{-1/(n-1)}\|f\|_2^2.
\end{equation}
Both coefficients are optimal.

For $1<p<n$, set
\begin{equation}\label{def:KN}
	K_N=K N^{1/q-1/p}=K N^{-(p-1)/(p(n-1))}.
\end{equation}

Fix $n\ge2$, $1<p<n$, an integer $\ell\ge1$, and $\theta>0$, and let
$q=p(n-1)/(n-p)$. Let $\mathcal U_\ell$ denote the set of all
$u\in W^{1,p}(B^n)$ whose trace $f=\operatorname{Tr}u$ satisfies \eqref{mom}.
The set of admissible gradient coefficients is
\[
 \mathcal A_\theta=
 \bigl\{A>0 \bigm| \exists\, C\ge0,\ \forall u\in\mathcal U_\ell,\quad
 \|f\|_q^\theta\le A\|\nabla u\|_{L^p(B^n)}^\theta+C\|f\|_p^\theta\bigr\}.
\]
The constant $C$ may depend on $n,p,\ell,\theta$ and $A$ and is uniform
over all such $u$.

Our main result determines $\inf\mathcal A_\theta$ and the powers
$\theta$ for which this infimum is attained.

\begin{theorem}\label{allpowers}
Let $1<p<n$, with $q$ as in \eqref{half}, and take $N=2,n+1,2n$
for $\ell=1,2,3$, respectively. Fix $\theta>0$ and let $K_N$ be as in \eqref{def:KN}.
\begin{enumerate}
\item[\textup{(i)}]
$\inf\mathcal A_\theta=K_N^\theta$.
\item[\textup{(ii)}]
The inequality
\begin{equation}\label{powers}
 \|f\|_q^\theta\le K_N^\theta\|\nabla u\|_{L^p(B^n)}^\theta+C\|f\|_p^\theta
\end{equation}
holds with some $C<\infty$ for all $u\in\mathcal U_\ell$ if and only if
$\theta\in\mathcal I_{n,p}$, where $\mathcal I_{n,p}$ is given by \eqref{def:range}.
\end{enumerate}
\end{theorem}

On $\mathbb S^1$, equally spaced points allow us to treat moments of
arbitrary degree.

\begin{remark}\label{rem:disk}
For $n=2$, Theorem~\ref{allpowers} holds for every integer $\ell\ge1$
with $N=\ell+1$.
\end{remark}

Taking $\theta=p$ in Theorem~\ref{allpowers}, we obtain a criterion
in terms of $n$ and $p$.

\begin{corollary}\label{cor:natural}
Let $n,p,\ell,N$ be as in Theorem~\ref{allpowers} or Remark~\ref{rem:disk},
with $q,K$ as in \eqref{half}. For all $u\in W^{1,p}(B^n)$ whose trace satisfies \eqref{mom}, the estimate
\begin{equation}\label{eq:natural}
 \|f\|_q^p\le N^{-(p-1)/(n-1)}K^p\int_{B^n}|\nabla u|^p\,dx+C\|f\|_p^p
\end{equation}
holds with a common $C<\infty$ if and only if $p\le2$ or $p>(n+1)/2$.
\end{corollary}

We compare Theorem~\ref{allpowers} with the unconstrained estimate \eqref{def:manifold} and the first-moment estimate \eqref{eq:Li}.

\begin{remark}
Jiang, Shu and Wang~\cite{JSW} determined the range $\mathcal I_{n,p}$ in \eqref{def:range}
for the unconstrained inequality \eqref{def:manifold}. On the unit ball,
Theorem~\ref{allpowers} gives the coefficient $K_N^\theta$ from \eqref{def:KN}, namely
\[
 K_N^\theta=N^{-\frac{(p-1)\theta}{p(n-1)}}K^\theta<K^\theta
\]
under \eqref{mom} for the same powers $\theta\in\mathcal I_{n,p}$.
For $p=2$ and $\ell=1$, both coefficients in \eqref{eq:Li} are optimal,
and equality holds precisely for constant functions~\cite[Theorem~1.1]{Li}.
Raising \eqref{eq:Li} to the power $\theta/2$
gives \eqref{powers} for $0<\theta\le2$, since
$(a+b)^{\theta/2}\le a^{\theta/2}+b^{\theta/2}$ for $a,b\ge0$.
For $\theta>2$, \eqref{powers} fails at $K_2^\theta$ by Theorem~\ref{thm:necessary}.
\end{remark}

\textit{Proof outline for Theorem~\ref{allpowers}.}
The main difficulty is to prove \eqref{powers} at the coefficient
$K_N^\theta$. For $A>K_N^\theta$, the constant $C_A$ in
\eqref{eq:larger-coefficient} may depend on $A$, so passing to the limit
$A\downarrow K_N^\theta$ requires a uniform bound on $C_A$. We use $N$ points $\xi_1,\ldots,\xi_N$ satisfying \eqref{design}
and a polynomial $P$ satisfying \eqref{dual} with the same $N$.

In Section~\ref{tests}, we use $w_\lambda(x)=\sum_{i=1}^N v_\lambda(R_i^{-1}x)$
from \eqref{def:tests}. The $i$th term is supported near $\xi_i$, and the supports
are pairwise disjoint. By \eqref{design}, the trace of $w_\lambda+a$ satisfies \eqref{mom}
for every $a\ge0$. Taking $a=0$ in this construction gives
$A\ge K_N^\theta$ for every $A\in\mathcal A_\theta$ by \eqref{eq:sharp-test}.
For $A=K_N^\theta$, we use the tests of Jiang, Shu and
Wang~\cite[Section~3]{JSW} at these $N$ points to obtain
$\theta\in\mathcal I_{n,p}$ as a necessary condition.

For the measure $\nu$ in
\eqref{eq:concentration-measures}, \eqref{dual} gives
$\nu(\{e\})\le 1/N$ for every $e\in\mathbb S^{n-1}$.
Together with the trace concentration--compactness theorem
\cite[Theorem~4.1]{FBSS}, this gives \eqref{eq:larger-coefficient} for every
$A>K_N^\theta$, as in the almost sharp estimates of Hang and Wang~\cite{HW}
and Chen, Wei and Wu~\cite{CWW}. Section~\ref{sec:concentration} thus gives
$A_*=K_N^\theta$.

For the converse, fix $\theta\in\mathcal I_{n,p}$ and take $A=K_N^\theta$.
If \eqref{powers} fails, choose $u_k$ violating it with $C=k$ and rescale
$u_k$ so that its trace $f_k$ satisfies
\begin{equation}\label{def:seq}
 \|f_k\|_q=1,\qquad F_k=\|f_k\|_p<k^{-1/\theta}\xrightarrow{k\to\infty}0 .
\end{equation}
By \eqref{eq:limiting-measures},
$|f_k|^q\,dS\rightharpoonup N^{-1}\sum_{i=1}^N\delta_{\xi_i}$.
For each $k$, let $m_i=\nu_i(\mathbb S^{n-1})$ and $\delta_i=1-|z_i|^2$
for the local measures $\nu_i$ in \eqref{def:local}. Using $P$, we obtain
$m_i-1/N\le C\delta_i$. This use of the variance follows Frank, Jin, Wang
and Xiong~\cite[Section~2]{FJWX}.

For $\theta\le p$, the cutoffs near the $N$ points contribute at most
$CF_k^p\le CF_k^\theta$ for large $k$. When $\theta>p$, however,
$F_k^p/F_k^\theta\to\infty$. We therefore compare $f_k$ near each $\xi_i$
with the trace of $u_k$ on $\partial\Omega_i$, where the $\Omega_i$ are
pairwise disjoint. By \eqref{jump}, the $p$th power of the local $L^q$
norm of the difference is bounded by $C\int_G|\nabla u_k|^p\,dx$,
where $G=B^n\setminus\bigcup_i\overline\Omega_i$.

In both cases, the lower bound \eqref{eq:sufficient-lower} in
Section~\ref{sec:localization} contradicts \eqref{badpower}. Indeed,
\[
 N^{1-r}-CF_k^\theta
 \le K^p\int_{B^n}|\nabla u_k|^p\,dx
 \le N^{1-r}-ckF_k^\theta .
\]
Dividing $ckF_k^\theta\le CF_k^\theta$ by $F_k^\theta>0$ gives
$ck\le C$ for arbitrarily large $k$.

Section~\ref{sec:main-proofs} verifies \eqref{design} and \eqref{dual}
for each pair $(\ell,N)$ in Theorem~\ref{allpowers} and deduces
Corollary~\ref{cor:natural} by setting $\theta=p$.

\section{Test functions and bounds on the power}\label{tests}

For positive integers $\ell$ and $N$, we assume that $N$ distinct points
$\xi_1,\ldots,\xi_N\in\mathbb S^{n-1}$ give the exact average of every
polynomial of degree at most $\ell$,
\begin{equation}\label{design}
 \frac1N\sum_{i=1}^N H(\xi_i)
 =\frac{1}{|\mathbb S^{n-1}|}\int_{\mathbb S^{n-1}} H\,dS
 \qquad (H\in\mathcal P_\ell).
\end{equation}

The points in \eqref{design} allow us to test \eqref{powers} at
$K_N^\theta$ while satisfying all the moment conditions in \eqref{mom}.

\begin{theorem}\label{thm:necessary}
Suppose \eqref{design} holds and $1<p<n$, with $q$ and $K_N$ as in
\eqref{half} and \eqref{def:KN}. If, for some $\theta>0$ and $C<\infty$,
\eqref{powers} holds for every $u\in\mathcal U_\ell$, then
$\theta\in\mathcal I_{n,p}$ as defined in \eqref{def:range}.
\end{theorem}

\begin{proof}
\textbf{Step 1. The moment conditions for $w_\lambda+a$.}
To see how \eqref{design} enters the construction, we first write the
test function near the north pole. Put
\begin{equation}\label{def:alpha}
 \alpha=\frac{n-p}{p-1},\qquad e=(0,\ldots,0,1).
\end{equation}
For each $\xi_i$ in \eqref{design}, let $R_i\in O(n)$ satisfy $R_i e=\xi_i$.
For sufficiently small $\rho>0$, the balls $R_i B_\rho(e)=B_\rho(\xi_i)$
have disjoint closures. The area they cover on the sphere tends to zero
as $\rho\downarrow0$. We can thus choose $\rho$ so that
\[
 |E|>0,\qquad E=\mathbb S^{n-1}\setminus\bigcup_i B_\rho(\xi_i).
\]

Let $\chi\in C_c^\infty(B_\rho(e))$ be radial about $e$, with
$0\le\chi\le1$ and $\chi=1$ on $B_{\rho/2}(e)$. For $0<\lambda<1/2$, define
\begin{equation}\label{def:tests}
 U_\lambda(x)=\lambda^{\alpha/p}|x-(1+\lambda)e|^{-\alpha},\qquad
 v_\lambda=\chi U_\lambda,\qquad
 w_\lambda(x)=\sum_{i=1}^N v_\lambda(R_i^{-1}x).
\end{equation}

On the sphere, both $\chi(x)$ and $U_\lambda(x)$ depend only on $x\cdot e$.
Thus we may write
$v_\lambda(x)=g_\lambda(x\cdot e)$ on $\mathbb S^{n-1}$.
Then $v_\lambda(R_i^{-1}x)=g_\lambda(x\cdot\xi_i)$ and
$\operatorname{supp}(v_\lambda\circ R_i^{-1})\subset B_\rho(\xi_i)$.
For $a\ge0$, put $J(s)=|g_\lambda(s)+a|^q-a^q$ on $[-1,1]$.
At most one summand in $w_\lambda(x)$ is nonzero, so
\[
 |w_\lambda(x)+a|^q=a^q+\sum_{i=1}^N J(x\cdot\xi_i),
 \qquad x\in\mathbb S^{n-1}.
\]
For $n\ge3$ and $H$ a spherical harmonic of degree $1\le d\le\ell$,
Funk--Hecke~\cite[Theorem~3]{Seeley} gives
\[
 \int_{\mathbb S^{n-1}} H(x)|w_\lambda(x)+a|^q\,dS
 =c_d\sum_{i=1}^N H(\xi_i)=0
\]
by \eqref{design}. On $\mathbb S^1$, let $t,t_i$ be the angles of
$x,\xi_i$, so $x\cdot\xi_i=\cos(t-t_i)$. For $0<|d|\le\ell$, a change of variables gives
\[
 \int_0^{2\pi}e^{idt}J(\cos(t-t_i))\,dt
 =e^{idt_i}\int_0^{2\pi}e^{ids}J(\cos s)\,ds .
\]
Equation \eqref{design} gives $\sum_i e^{idt_i}=0$.
The zero-average polynomials in
$\mathcal P_\ell$ restrict to sums of spherical harmonics of degrees
$1,\ldots,\ell$, so \eqref{mom-zero} and \eqref{mom} hold.

\textbf{Step 2. Estimates for the fixed cutoff.}
With $K$ as in \eqref{half} and $r=p/q$ as in \eqref{def:trace}, set
\begin{equation}\label{def:D}
 \mathcal D(v)=\|v\|_q^p-K^p\|\nabla v\|_{L^p(B^n)}^p .
\end{equation}
For $U_\lambda$ in \eqref{def:tests},
we have $\alpha q=n+\alpha$ and $\alpha q/p=1+\alpha$.
As $\lambda\downarrow0$, Jiang, Shu and Wang~\cite[Lemma~3.1]{JSW} give
\begin{equation}\label{def:M}
 \|U_\lambda\|_q^q\longrightarrow M=
 \int_{\mathbb R^{n-1}}(1+|z|^2)^{-(n+\alpha)/2}\,dz>0 .
\end{equation}
As $\lambda\downarrow0$, Jiang--Shu--Wang~\cite[Lemmas~3.2 and~3.3]{JSW} give
\begin{equation}\label{uncut}
 \mathcal D(U_\lambda)\asymp
 \begin{cases}
 \lambda,&\alpha>1,\\
 \lambda\log(1/\lambda),&\alpha=1,\\
 \lambda^\alpha,&\alpha<1,
 \end{cases}
 \qquad
 \|U_\lambda\|_p^p\le C
 \begin{cases}
 \lambda^{p-1},&\alpha>p-1,\\
 \lambda^{p-1}\log(1/\lambda),&\alpha=p-1,\\
 \lambda^\alpha,&\alpha<p-1 .
 \end{cases}
\end{equation}
Here $\asymp$ denotes two-sided bounds by positive constants.
Thus we have $K^p\|\nabla U_\lambda\|_{L^p(B^n)}^p\to M^r$ as $\lambda\downarrow0$.

For $x\in\overline{B^n}$ with $|x-e|\ge\rho/2$, the inequality
$|x-(1+\lambda)e|\ge|x-e|$ gives
$|U_\lambda(x)|+|\nabla U_\lambda(x)|\le C_\chi\lambda^{\alpha/p}$.
Since $\chi=1$ on $B_{\rho/2}(e)$, we obtain
\begin{align}
 \left|\|\nabla v_\lambda\|_{L^p(B^n)}^p
       -\|\nabla U_\lambda\|_{L^p(B^n)}^p\right|
 &\le C_\chi\lambda^\alpha,\label{eq:cutoff-energy}\\
 0\le\|U_\lambda\|_q^q-\|v_\lambda\|_q^q
 &\le C_\chi\lambda^{1+\alpha}.\label{eq:cutoff-trace}
\end{align}
By \eqref{eq:cutoff-energy}, \eqref{eq:cutoff-trace} and \eqref{def:M}, we obtain
\begin{equation}\label{cutdef}
 \mathcal D(v_\lambda)=\mathcal D(U_\lambda)+O_\chi(\lambda^\alpha),
 \qquad \|w_\lambda\|_p^p=N\|v_\lambda\|_p^p\le N\|U_\lambda\|_p^p .
\end{equation}

Since the supports are disjoint, taking $\lambda\downarrow0$ gives
\begin{equation}\label{eq:sharp-test}
 \frac{\|w_\lambda\|_q^\theta}{\|\nabla w_\lambda\|_{L^p(B^n)}^\theta}
 \longrightarrow K_N^\theta,\qquad \|w_\lambda\|_p\to0 .
\end{equation}
For $t\in\mathbb R$, write
\begin{equation}\label{def:positive-part}
 t_+=\max\{t,0\}.
\end{equation}
For $a=a(\lambda)\ge0$ with $a(\lambda)\to0$ as $\lambda\downarrow0$, set
\begin{equation}\label{def:shift}
 D_\lambda(a)=\|w_\lambda+a\|_q^p
 -N^{r-1}K^p\int_{B^n}|\nabla w_\lambda|^p dx .
\end{equation}
As $\lambda\downarrow0$, the terms
$\|w_\lambda+a\|_q^p$ and $K_N^p\|\nabla w_\lambda\|_{L^p(B^n)}^p$
in \eqref{def:shift} tend to $N^rM^r>0$ as $\lambda\downarrow0$. Assume
\eqref{powers} holds. Since $K_N^p=N^{r-1}K^p$ and the trace of
$w_\lambda+a$ satisfies \eqref{mom}, the mean value theorem gives
\begin{equation}\label{necess}
 D_\lambda(a)
 \le C\bigl(\|w_\lambda+a\|_q^\theta
      -K_N^\theta\|\nabla w_\lambda\|_{L^p(B^n)}^\theta\bigr)_+
 \le C(\|w_\lambda\|_p+a)^\theta .
\end{equation}

\textbf{Step 3. Bounds from fixed cutoffs.}
Following \cite[Proposition~3.3]{JSW}, we test \eqref{powers} with $w_\lambda+a$
and choose $a>0$ to obtain a lower bound for $D_\lambda(a)$.
We first prove $\theta\le q$, where $q=p(n-1)/(n-p)$ is defined in \eqref{half}. Write
$S_\lambda=(\|w_\lambda\|_p+a)^p$ and $\Lambda=1+\log(1/\lambda)$.
If $D_\lambda(a)\ge c\lambda^s$ and
$S_\lambda\le C\lambda^t\Lambda^\gamma$ with $s,t>0$, then
\eqref{necess} implies $s\ge t\theta/p$, since a negative power of
$\lambda$ dominates any power of $\Lambda$.
By disjointness, \eqref{def:shift}, \eqref{cutdef} and \eqref{uncut}, we have
\begin{equation}\label{eq:fixed-D-lower}
 D_\lambda(0)=N^r\mathcal D(v_\lambda)
 \ge -C_\chi\lambda^\alpha .
\end{equation}
On the set $E$ from Step~1, $w_\lambda=0$. Let
$\Sigma_\lambda=\mathbb S^{n-1}\cap B_\lambda(\xi_1)$
and $Q_\lambda(a)=\|w_\lambda+a\|_q^q$. For small $\lambda$,
$R_1^{-1}\Sigma_\lambda\subset\{\chi=1\}$ and
$|R_1^{-1}x-(1+\lambda)e|\le2\lambda$ on $\Sigma_\lambda$. Thus we obtain
\[
 |E|>0,\qquad |\Sigma_\lambda|\asymp\lambda^{n-1},\qquad
 \inf_{\Sigma_\lambda} w_\lambda\ge
 \lambda^{\alpha/p}(2\lambda)^{-\alpha}
 =2^{-\alpha}\lambda^{-(n-p)/p}.
\]
By convexity and $n-1-q(n-p)/p=0$, we obtain
\begin{align*}
 Q_\lambda(a)-Q_\lambda(0)
 &\ge |E|a^q+qa\int_{\Sigma_\lambda} w_\lambda^{q-1}\,dS\\
 &\ge c(a^q+a\lambda^{n-1-(q-1)(n-p)/p})
 =c(a^q+a\lambda^{(n-p)/p}).
\end{align*}
Since $Q_\lambda(a)\to NM$ as $\lambda\downarrow0$ and $0<r<1$, we obtain
\begin{equation}\label{shifts}
 D_\lambda(a)-D_\lambda(0)
 \ge rQ_\lambda(a)^{r-1}(Q_\lambda(a)-Q_\lambda(0))
 \ge c(a^q+a\lambda^{(n-p)/p}).
\end{equation}
For $a=1/\log(1/\lambda)$, \eqref{uncut} and \eqref{cutdef} give
$\|w_\lambda\|_p=o(a)$, and $\lambda^\alpha=o(a^q)$. Combining
\eqref{necess}, \eqref{eq:fixed-D-lower} and \eqref{shifts} gives
\[
 ca^q\le D_\lambda(a)\le Ca^\theta .
\]
Letting $a\downarrow0$ gives
\begin{equation}\label{eq:necessary-q}
 \theta\le q.
\end{equation}

If $\alpha<1$ and $\alpha\le p-1$, take $a=B\lambda^{\alpha/p}$
with $cB>C_\chi+1$. Since $(n-p+\alpha)/p=\alpha$,
\eqref{uncut}, \eqref{cutdef}, \eqref{eq:fixed-D-lower} and \eqref{shifts} give
\[
 D_\lambda(a)\ge\lambda^\alpha,\qquad
 S_\lambda\le C_B\lambda^\alpha\Lambda .
\]
Thus \eqref{necess} gives
\begin{equation}\label{eq:necessary-p}
 \theta\le p \qquad (\alpha<1,\ \alpha\le p-1).
\end{equation}
For $n=2$, $\sqrt2<p<(1+\sqrt5)/2$, one has
$\alpha>p-1$ and $\alpha>1/p$.
For $a=\lambda^{(p-1)/p}$, we have
\[
 a\lambda^{(2-p)/p}=\lambda^{1/p},\qquad
 \lambda^\alpha=o(\lambda^{1/p}),\qquad
 \|w_\lambda\|_p^p=O(\lambda^{p-1}).
\]
By \eqref{eq:fixed-D-lower} and \eqref{shifts}, we have
$D_\lambda(a)\ge c\lambda^{1/p}$, and $S_\lambda\le C\lambda^{p-1}$.
Equation \eqref{necess} therefore gives $\theta\le1/(p-1)$.

We next take $a=0$ in \eqref{necess} and assume $n\ge3$ and $\alpha\ge1$.
By \eqref{uncut}, \eqref{cutdef} and \eqref{eq:fixed-D-lower}, we obtain
\begin{equation}\label{eq:fixed-D-positive}
 D_\lambda(0)\ge
 \begin{cases}
 c\lambda-C_\chi\lambda^\alpha\ge c\lambda/2,&\alpha>1,\\
 c\lambda\log(1/\lambda)-C_\chi\lambda\ge c\lambda\log(1/\lambda)/2,&\alpha=1
 \end{cases}
\end{equation}
for small $\lambda$.
If $\alpha\ge\max\{1,p-1\}$, then \eqref{eq:fixed-D-positive} gives
$D_\lambda(0)\ge c\lambda$, and \eqref{uncut} and \eqref{cutdef} give
$S_\lambda\le C\lambda^{p-1}\Lambda$. By \eqref{necess}, we conclude that
\begin{equation}\label{eq:necessary-conjugate}
 \theta\le\frac{p}{p-1}\qquad (\alpha\ge\max\{1,p-1\}).
\end{equation}
If $\alpha=1<p-1$, then
$D_\lambda(0)\ge c\lambda\log(1/\lambda)$ and $S_\lambda\le C\lambda$
by \eqref{uncut} and \eqref{cutdef}. The logarithm in \eqref{eq:fixed-D-positive}
forces the strict bound
\begin{equation}\label{eq:necessary-strict}
 \theta<p\qquad (\alpha=1<p-1)
\end{equation}
in \eqref{necess}.

\textbf{Step 4. Positive truncation and the full range.}
Suppose $1<\alpha<p-1$. Take
$v=(U_\lambda-h_\lambda)_+$ with $h_\lambda=\varepsilon\lambda U_\lambda(e)$.
For fixed sufficiently small $\varepsilon>0$, the proof of
\cite[Proposition~3.4, equations (3.14)--(3.15)]{JSW} gives
\[
 \mathcal D(v)\ge c\lambda,\qquad
 \|v\|_p^p\le C_\varepsilon\lambda^{p-(p-1)/\alpha},\qquad
 \|v\|_q^p,\ K^p\|\nabla v\|_{L^p(B^n)}^p\xrightarrow{\lambda\downarrow0}M^r .
\]
The definition of $v$ gives
$\operatorname{supp}v\subseteq\overline{B}_{\varepsilon^{-1/\alpha}\lambda^{1-1/\alpha}}\bigl((1+\lambda)e\bigr)$.
Thus, for sufficiently small $\lambda$, we have
\[
 \operatorname{supp}(v\circ R_i^{-1})\cap
 \operatorname{supp}(v\circ R_j^{-1})=\varnothing\qquad(i\ne j).
\]
For $x\in\mathbb S^{n-1}$, $v(R_i^{-1}x)$ depends only on $x\cdot\xi_i$.
Thus the trace of $w=\sum_i v\circ R_i^{-1}$ satisfies \eqref{mom} by Step~1.
The disjoint supports and $K_N^p=N^{r-1}K^p$ from \eqref{def:KN} give
\[
 \|w\|_q^p-K_N^p\|\nabla w\|_{L^p(B^n)}^p=N^r\mathcal D(v),
 \qquad \|w\|_p^p=N\|v\|_p^p .
\]
Both $\|w\|_q^p$ and $K_N^p\|\nabla w\|_{L^p(B^n)}^p$ tend to $N^rM^r>0$ as $\lambda\downarrow0$.
As in \eqref{necess}, the mean value theorem and \eqref{powers} give
\[
 c\lambda\le N^r\mathcal D(v)\le C\|w\|_p^\theta
 \le C_\varepsilon\lambda^{[p-(p-1)/\alpha]\theta/p}.
\]
If $[p-(p-1)/\alpha]\theta/p>1$, the right-hand side is $o(\lambda)$.
Hence we conclude that
\begin{equation}\label{eq:necessary-truncation}
 \theta\le\frac{p}{p-(p-1)/\alpha}
 =\frac{p(n-p)}{p(n-p)-(p-1)^2}\qquad (1<\alpha<p-1).
\end{equation}

For $n\ge3$, solving for $p$ gives
\[
 q=\frac{p}{p-1}\quad\Longleftrightarrow\quad p=2-\frac{1}{n}.
\]
Solving $\alpha=p-1$ gives $p=(1+\sqrt{4n-3})/2$, while solving
$\alpha=1$ gives $p=(n+1)/2$.
By \eqref{eq:necessary-q}, we have $\theta\le q$ for $1<p\le 2-1/n$.
By \eqref{eq:necessary-conjugate}, we have $\theta\le p/(p-1)$ for
$2-1/n<p\le(1+\sqrt{4n-3})/2$.
For $(1+\sqrt{4n-3})/2<p<(n+1)/2$, \eqref{eq:necessary-truncation} gives
$\theta\le p(n-p)/[p(n-p)-(p-1)^2]$.
At $p=(n+1)/2$, \eqref{eq:necessary-strict} gives $\theta<p$ for $n\ge4$,
while \eqref{eq:necessary-conjugate} gives $\theta\le2$ for $n=3$.
For $(n+1)/2<p<n$, \eqref{eq:necessary-p} gives $\theta\le p$.
This proves the bounds in \eqref{threshold} for $n\ge3$.

For $n=2$, Step~3 gives
\[
 \theta\le
 \begin{cases}
 q, & 1<p\le\sqrt2,\\
 1/(p-1), & \sqrt2<p<(1+\sqrt5)/2,\\
 p, & (1+\sqrt5)/2\le p<2.
 \end{cases}
\]
This is \eqref{threshold2}. In both cases, $\theta\in\mathcal I_{n,p}$
by \eqref{def:range}.
\end{proof}

\section{The gradient coefficient}\label{sec:concentration}

Assume that a polynomial $P$ satisfies
\begin{equation}\label{dual}
 \begin{gathered}
 \deg P\le\ell,\qquad P\ge0\ \text{on }[-1,1],\qquad P(1)>0,\\
 \frac{1}{|\mathbb S^{n-1}|}\int_{\mathbb S^{n-1}}P(e\cdot x)\,dS
 =\frac{P(1)}{N}\qquad(e\in\mathbb S^{n-1}).
 \end{gathered}
\end{equation}

We fix $\theta$ and vary the gradient coefficient in \eqref{powers}.

\begin{theorem}\label{thm:coefficient}
Let $1<p<n$, with $q$ as in \eqref{half}, $r$ as in \eqref{def:trace} and $K_N$ as in \eqref{def:KN}.
Assume \eqref{design} and \eqref{dual}. For every $\theta>0$, $A_*=K_N^\theta$, where
\begin{equation}\label{def:optimal-coefficient}
A_*=\inf\mathcal A_\theta.
\end{equation}

\end{theorem}

To get this theorem, we first bound
the energy from below and determine the limiting measures in the case
of equality.

\begin{lemma}\label{lem:concentration}
Let $n\ge2$, $1<p<n$, $q=p(n-1)/(n-p)$ and $r=p/q$.
Let $K=K(n,p)$ be the sharp half-space trace constant in \eqref{half}.
Fix positive integers $\ell,N$ for which a polynomial $P$ satisfies \eqref{dual}.
For each $k\ge1$, let $u_k\in W^{1,p}(B^n)$, write $f_k=\operatorname{Tr}u_k$
on $\partial B^n=\mathbb S^{n-1}$, and set
\[
 E_k=\int_{B^n}|\nabla u_k|^p\,dx .
\]
Assume that each $f_k$ satisfies the moment condition \eqref{mom} and that
\[
 \sup_{k\ge1}E_k<\infty,\qquad
 \int_{\mathbb S^{n-1}}|f_k|^q\,dS=1\quad(k\ge1),\qquad
 \int_{\mathbb S^{n-1}}|f_k|^p\,dS\xrightarrow{k\to\infty}0 .
\]
Here $dx$ denotes volume measure on $B^n$ and $dS$ surface measure on its boundary.
Then we have
\begin{equation}\label{eq:energy-lower}
 K^p\liminf_{k\to\infty}E_k\ge N^{1-r}.
\end{equation}
If $K^pE_k\to N^{1-r}$ as $k\to\infty$, then, up to a subsequence,
$u_k\to0$ in $L^p(B^n)$ and there are distinct points
$\xi_1,\ldots,\xi_N\in\mathbb S^{n-1}$ such that, as measures on $\overline{B^n}$,
\begin{equation}\label{eq:limiting-measures}
 |f_k|^q\,dS\rightharpoonup \frac1N\sum_{i=1}^N\delta_{\xi_i},
 \qquad K^p|\nabla u_k|^p\,dx\rightharpoonup N^{-r}\sum_{i=1}^N\delta_{\xi_i}.
\end{equation}
Here $\delta_{\xi_i}$ is the Dirac measure at $\xi_i$, and convergence is
tested against continuous functions on $\overline{B^n}$.
\end{lemma}
\begin{proof}
Set $E_*=\liminf_{k\to\infty}E_k$.
By the boundary Poincar\'e inequality, we have
\[
 \|u_k\|_{W^{1,p}(B^n)}\le C\bigl(E_k^{1/p}+\|f_k\|_p\bigr)\le C'.
\]
By the definition of $E_*$ and compactness, we may assume, up to a subsequence, that as $k\to\infty$
\[
 E_k\to E_*,\qquad u_k\rightharpoonup u\ \text{in }W^{1,p}(B^n),\qquad
 u_k\to u\ \text{in }L^p(B^n).
\]
Since
$f_k\rightharpoonup\operatorname{Tr}u$ in $L^p(\partial B^n)$ and $\|f_k\|_p\to0$ as $k\to\infty$,
we have $\operatorname{Tr}u=0$.
The trace concentration theorem \cite[Theorems~4.1 and~6.4]{FBSS},
with local trace constant $K^{-1}$, yields, as $k\to\infty$,
\begin{equation}\label{eq:concentration-measures}
 \begin{aligned}
 |f_k|^q\,dS &\rightharpoonup \nu=\sum_i t_i\delta_{\xi_i},\\
 |\nabla u_k|^p\,dx &\rightharpoonup \mu
 \ \ge\ |\nabla u|^p\,dx+K^{-p}\sum_i t_i^r\delta_{\xi_i},
 \end{aligned}
\end{equation}
where $t_i>0$ and the $\xi_i\in\partial B^n$ are distinct.
Since the measures converge weakly on $\overline{B^n}$, we may take
$\varphi\equiv1$ in both limits in \eqref{eq:concentration-measures}.
Using $\|f_k\|_q=1$ and $E_k\to E_*$ on this subsequence, we obtain
\[
 \begin{aligned}
 \sum_i t_i
 &=\int_{\overline{B^n}}1\,d\nu
 =\lim_{k\to\infty}\int_{\partial B^n}|f_k|^q\,dS=1,\\
 \mu(\overline{B^n})
 &=\int_{\overline{B^n}}1\,d\mu
 =\lim_{k\to\infty}\int_{B^n}|\nabla u_k|^p\,dx
 =\lim_{k\to\infty}E_k=E_* .
 \end{aligned}
\]

For each $i$, apply \eqref{mom} with $H(x)=P(\xi_i\cdot x)$. By $P\ge0$ and \eqref{dual}, we obtain
\[
 P(1)t_i\le\int_{\partial B^n}H\,d\nu
 =\lim_{k\to\infty}\int_{\partial B^n}H|f_k|^q\,dS
 =\overline H=\frac{P(1)}N .
\]
Since $P(1)>0$, we obtain $t_i\le 1/N$. Since $0<r<1$, we have $t_i^{r-1}\ge N^{1-r}$, so summing over $i$ gives
\[
 K^pE_*\ge\sum_i t_i^r
 =\sum_i t_i\,t_i^{r-1}\ge N^{1-r}\sum_i t_i=N^{1-r}.
\]
This proves \eqref{eq:energy-lower}.

Now assume $K^pE_k\to N^{1-r}$ as $k\to\infty$. Since $K^pE_*=N^{1-r}$, the bounds
$N^{1-r}\le\sum_i t_i^r\le K^pE_*$ give
\[
 \sum_i t_i^r=N^{1-r}=K^p\mu(\overline{B^n}).
\]
First, using $\sum_i t_i=1$, we obtain
\[
 \sum_i t_i\bigl(t_i^{r-1}-N^{1-r}\bigr)
 =\sum_i t_i^r-N^{1-r}\sum_i t_i=0.
\]
Since $0<t_j\le1/N$ and $r<1$, we have $t_j^{r-1}\ge N^{1-r}$ for every $j$.
Thus, for each $i$, we obtain
\[
 0\le t_i\bigl(t_i^{r-1}-N^{1-r}\bigr)
 \le\sum_j t_j\bigl(t_j^{r-1}-N^{1-r}\bigr)=0.
\]
Since $t_i>0$, we have $t_i^{r-1}=N^{1-r}$,
or equivalently $t_i=1/N$, for every $i$. Hence
\[
 \sum_i 1=N\sum_i t_i=N,\qquad
 \nu=\frac1N\sum_{i=1}^N\delta_{\xi_i}.
\]

By \eqref{eq:concentration-measures}, the measure
\(\sigma:=K^p\mu-N^{-r}\sum_{i=1}^N\delta_{\xi_i}\) is nonnegative.
For every Borel set $E\subseteq\overline{B^n}$, we have
\[
 0\le\sigma(E)\le\sigma(\overline{B^n})
 =K^p\mu(\overline{B^n})-N\cdot N^{-r}=N^{1-r}-N^{1-r}=0.
\]
Thus $\sigma=0$, which gives $K^p\mu=N^{-r}\sum_{i=1}^N\delta_{\xi_i}$
and proves \eqref{eq:limiting-measures}. Since $\xi_i\in\partial B^n$,
we have $\delta_{\xi_i}(B^n)=0$ for every $i$. By \eqref{eq:concentration-measures}, we obtain
\[
 0\le\int_{B^n}|\nabla u|^p\,dx\le\mu(B^n)=0.
\]
Since $\nabla u=0$ a.e. in $B^n$ and $\operatorname{Tr}u=0$, the boundary
Poincar\'e inequality gives $u=0$. Thus $u_k\to0$ in $L^p(B^n)$
as $k\to\infty$ along this subsequence.
\end{proof}

\begin{proof}[Proof of Theorem~\ref{thm:coefficient}]
Fix $\theta>0$, with $A_*,K_N$ as in \eqref{def:optimal-coefficient} and \eqref{def:KN},
and $q$ as in \eqref{half} and $r$ as in \eqref{def:trace}.

\textbf{Step 1. $A_*\le K_N^\theta$.}
Fix $A>K_N^\theta$. We show that there exists $C_A<\infty$ such that
\begin{equation}\label{eq:larger-coefficient}
 \|f\|_q^\theta
 \le A\|\nabla u\|_{L^p(B^n)}^\theta+C_A\|f\|_p^\theta
\end{equation}
for all $u\in W^{1,p}(B^n)$ whose trace $f$ satisfies \eqref{mom}.
If \eqref{eq:larger-coefficient} fails, choose $u_k$ with trace $f_k$
satisfying \eqref{mom} and normalize so that
\begin{equation}\label{eq:larger-counterexample}
 1=\|f_k\|_q^\theta>A\|\nabla u_k\|_{L^p(B^n)}^\theta+k\|f_k\|_p^\theta .
\end{equation}
Then $\|f_k\|_p\to0$ as $k\to\infty$ and $\|\nabla u_k\|_{L^p(B^n)}^p\le A^{-p/\theta}$.
Lemma~\ref{lem:concentration} gives
\[
 N^{1-r}\le K^p\liminf_{k\to\infty}\|\nabla u_k\|_{L^p(B^n)}^p
 \le K^p A^{-p/\theta}<N^{1-r},
\]
where the strict inequality follows from $A>K_N^\theta$.
Thus \eqref{eq:larger-coefficient} holds for every such $A$, and $A_*\le K_N^\theta$.

\textbf{Step 2. $A_*\ge K_N^\theta$.}
Suppose \eqref{eq:larger-coefficient} holds for some $A>0$ and $C_A<\infty$.
By \eqref{design}, the trace of $w_\lambda$ in \eqref{def:tests} satisfies
\eqref{mom}. Substituting $w_\lambda$ in \eqref{eq:larger-coefficient} gives
\[
 \frac{\|w_\lambda\|_q^\theta}{\|\nabla w_\lambda\|_{L^p(B^n)}^\theta}
 \le A+C_A\left(\frac{\|w_\lambda\|_p}
 {\|\nabla w_\lambda\|_{L^p(B^n)}}\right)^\theta .
\]
As $\lambda\downarrow0$, $\|w_\lambda\|_p\to0$ and
$\|\nabla w_\lambda\|_{L^p(B^n)}^p\to NK^{-p}M^r>0$ by
\eqref{def:M}, \eqref{cutdef} and \eqref{eq:sharp-test}.
As $\lambda\downarrow0$, the left-hand side tends to $K_N^\theta$ by \eqref{eq:sharp-test}, so
$K_N^\theta\le A$. Hence $A_*\ge K_N^\theta$ by \eqref{def:optimal-coefficient}.
\end{proof}

\section{Variance and localization}\label{sec:localization}

Theorem~\ref{thm:coefficient} gives the infimum $K_N^\theta$. We ask when \eqref{powers} holds at this value.

\begin{theorem}\label{thm:sufficient}
Let $1<p<n$, with $q$ as in \eqref{half} and $r$ as in \eqref{def:trace}.
Assume \eqref{design} and \eqref{dual}. If $\theta\in\mathcal I_{n,p}$ with $\mathcal I_{n,p}$ as in \eqref{def:range},
then \eqref{powers} holds.
\end{theorem}

\begin{proof}
Fix $\theta\in\mathcal I_{n,p}$ from \eqref{def:range}, with $q$ from \eqref{half}, $r$ from \eqref{def:trace} and $K_N$ from \eqref{def:KN}. If \eqref{powers} fails, for each
$k\ge1$ choose $u_k\in W^{1,p}(B^n)$ with $f_k=\operatorname{Tr}u_k$
satisfying \eqref{mom} and
\[
 1=\|f_k\|_q^\theta>
 K_N^\theta\|\nabla u_k\|_{L^p(B^n)}^\theta+k\|f_k\|_p^\theta .
\]
With $F_k=\|f_k\|_p$ as in \eqref{def:seq}, we obtain
\begin{equation}\label{badpower}
 F_k\xrightarrow{k\to\infty}0,\qquad
 K^p\int_{B^n}|\nabla u_k|^p\,dx
 <N^{1-r}(1-kF_k^\theta)^{p/\theta}
 \le N^{1-r}-c kF_k^\theta
\end{equation}
by $1-(1-t)^a\ge\min(1,a)t$ for $0\le t\le1$.
By Lemma~\ref{lem:concentration} and \eqref{badpower}, we have
$K^p\int_{B^n}|\nabla u_k|^p\,dx\to N^{1-r}$ as $k\to\infty$.
Up to a subsequence, the equality case of Lemma~\ref{lem:concentration} gives \eqref{eq:limiting-measures}
and $u_k\to0$ in $L^p(B^n)$ as $k\to\infty$. We fix this subsequence and the points
$\xi_1,\ldots,\xi_N$.

Claims~\ref{claim:small-powers} and~\ref{claim:large-powers} give,
for $\theta\le p$ and $\theta>p$, respectively,
\begin{equation}\label{eq:sufficient-lower}
 K^p\int_{B^n}|\nabla u_k|^p\,dx\ge N^{1-r}-CF_k^\theta
\end{equation}
for all large $k$, with $C$ independent of $k$. Combining \eqref{badpower}
and \eqref{eq:sufficient-lower} gives $ckF_k^\theta\le CF_k^\theta$.
Since $\|f_k\|_q=1$, we have $F_k>0$, so $ck\le C$ for all large $k$,
a contradiction. Hence \eqref{powers} holds for
$\theta\in\mathcal I_{n,p}$.
\end{proof}

To complete the proof, we establish \eqref{eq:sufficient-lower} using
the cutoffs in \eqref{def:eta} for $\theta\le p$ and trace comparison for $\theta>p$.
In the estimates for the sequence, write $u=u_k$, $f=f_k$, and $F=F_k$.
For quantities depending on $u_k$, all limits and $o(1)$ terms are taken as $k\to\infty$ along the subsequence in \eqref{eq:limiting-measures}.

\subsection{Local weights and variance}\label{sec:weight-variance}
The weights in \eqref{eq:limiting-measures} are all $1/N$. We estimate the weights before taking the limit.

\begin{proposition}\label{prop:local-weights}
Fix $n\ge2$, positive integers $\ell,N$, and a polynomial $P$ satisfying
\eqref{dual}. Let $\mu$ be a probability measure on $\mathbb S^{n-1}$
such that, with $\overline H$ as in \eqref{def:spherical-mean},
\begin{equation}\label{eq:probability-constraint}
 \int_{\mathbb S^{n-1}} H\,d\mu=\overline H
 \qquad(H\in\mathcal P_\ell).
\end{equation}
For positive measures $\nu_1,\ldots,\nu_N$ with
$\sum_i\nu_i\le\mu$ and $\nu_i(\mathbb S^{n-1})>0$, set
\begin{equation}\label{def:local}
 m_i=\nu_i(\mathbb S^{n-1}),\qquad z_i=m_i^{-1}\int_{\mathbb S^{n-1}} x\,d\nu_i,\qquad
 \delta_i=1-|z_i|^2,\qquad L=1-\sum_{i=1}^N m_i .
\end{equation}
For every $0<r<1$, there exists $C=C(P,N,r)$ such that
\begin{equation}\label{eq:local-powers}
 \sum_i m_i^r\ge N^{1-r}-rN^{1-r}L-C\left(L+\sum_i\delta_i\right)^2 .
\end{equation}
\end{proposition}
\begin{proof}
For $z_i$ in \eqref{def:local} and $i=1,\ldots,N$, set
\[
 e_i=
 \begin{cases}
 z_i/|z_i|,& z_i\ne0,\\
 (1,0,\ldots,0),& z_i=0.
 \end{cases}
 \qquad e_i\in\mathbb S^{n-1},\quad e_i\cdot z_i=|z_i|.
\]
By \eqref{dual} and \eqref{eq:probability-constraint}, we have
$\int P(e_i\cdot x)\,d\mu=P(1)/N$. Since
$P(t)\ge P(1)-\|P'\|_{L^\infty[-1,1]}(1-t)$, we have
\[
 m_i\big(P(1)-\|P'\|_\infty(1-|z_i|)\big)
 \le\int_{\mathbb S^{n-1}} P(e_i\cdot x)\,d\nu_i
 \le P(1)/N .
\]
Let $h_i=m_i-1/N$ and $(h_i)_+=\max\{h_i,0\}$ as in \eqref{def:positive-part}.
Since $|z_i|\le1$ and $m_i\le1$, the last inequality gives
\[
 P(1)(h_i)_+
 \le \|P'\|_\infty m_i(1-|z_i|)
 =\|P'\|_\infty\frac{m_i\delta_i}{1+|z_i|}
 \le \|P'\|_\infty\delta_i.
\]
By \eqref{def:local}, we have $\sum_i h_i=\sum_i m_i-1=-L$. Thus we obtain
\[
 \sum_{i=1}^N|h_i|
 =\sum_{i=1}^N\bigl(2(h_i)_+-h_i\bigr)
 =L+2\sum_{i=1}^N(h_i)_+
 \le L+\frac{2\|P'\|_\infty}{P(1)}\sum_{i=1}^N\delta_i.
\]
On $[1/(2N),1]$, the second derivative $r(r-1)t^{r-2}$ is bounded, so
Taylor's theorem at $1/N$ gives
\[
 \bigl|t^r-N^{-r}-rN^{1-r}(t-1/N)\bigr|\le C(t-1/N)^2.
\]
On $[0,1/(2N)]$, the function $t\mapsto t^r-N^{-r}-rN^{1-r}(t-1/N)$
is bounded by continuity, and $(t-1/N)^2\ge1/(4N^2)$.
Thus there exists $C=C(N,r)$ such that
\[
 t^r\ge N^{-r}+rN^{1-r}(t-1/N)-C(t-1/N)^2
 \qquad (0\le t\le1).
\]
Taking $t=m_i$ and summing over $i$, we obtain
\[
 \sum_i m_i^r\ge N^{1-r}-rN^{1-r}L-C\sum_i h_i^2 .
\]
Now $\sum_i h_i^2\le(\sum_i|h_i|)^2\le C(L+\sum_i\delta_i)^2$,
which proves \eqref{eq:local-powers}.
\end{proof}

The bound \eqref{eq:local-powers} contains the variances $\delta_i$. We therefore retain a variance term when applying \eqref{def:manifold}.

\begin{proposition}\label{variance}
Let $1<p<n$, $q$ as in \eqref{half} and $r$ as in \eqref{def:trace}.
Fix $\theta\in\mathcal I_{n,p}$ as in \eqref{def:range}.
Let $\Omega\subseteq B^n$ be a smooth domain and $\beta\in C^\infty(\overline\Omega)$
a positive function with $\beta=1$ on $\partial\Omega$.
For $v\in W^{1,p}(\Omega)$ with trace $g$, set
\begin{equation}\label{def:boundary-measure}
 m=\int_{\partial\Omega}|g|^q\,dS,\qquad dP_g=m^{-1}|g|^q\,dS,
 \qquad \bar x=\int_{\partial\Omega}x\,dP_g(x).
\end{equation}
Assume $0<m_{\min}\le m\le m_{\max}<\infty$, with both bounds fixed. Then we have
\begin{equation}\label{vargen}
 m^r\left(1+c\int_{\partial\Omega}
 |x-\bar x|^2\,dP_g(x)\right)
 \le K^p\int_\Omega\beta|\nabla v|^p dx
 +C\|g\|_{L^p(\partial\Omega)}^\theta .
\end{equation}
Here $K$ is the constant in \eqref{half}, $c=c(n,p)>0$, and $C=C(n,p,\theta,\Omega,\beta,m_{\min},m_{\max})$ is independent of $v$.
\end{proposition}
\begin{proof}
Use $m,P_g,\bar x$ from \eqref{def:boundary-measure} and $r=p/q$ from \eqref{def:trace}.
For each $j=1,\ldots,n$, define
\[
 b_+(x)=\tfrac12+\tfrac14 x_j,\qquad
 b_-(x)=\tfrac12-\tfrac14 x_j
 \qquad (x\in\overline\Omega).
\]
For each $b\in\{b_+,b_-\}$, set $\rho=(\beta b)^{1/(n-p)}$
and $\widehat g=\rho^2g_{\rm Eucl}$, where
$g_{\rm Eucl}$ is the Euclidean metric.
Then we have
\[
 |\nabla_{\widehat g}v|^p\,dV_{\widehat g}
 =\rho^{n-p}|\nabla v|^p\,dx=\beta b|\nabla v|^p\,dx,\qquad
 dS_{\widehat g}=\rho^{n-1}dS=b^{1/r}dS .
\]
Set $X=(\int_{\partial\Omega} b^{1/r}|g|^q\,dS)^r$,
$Y=K^p\int_\Omega\beta b|\nabla v|^p\,dx$ and $t=\theta/p$.
By \cite[Theorem~1.2]{JSW}, \eqref{def:manifold} on
$(\overline\Omega,\widehat g)$ gives
\[
 (X^t-Y^t)_+\le C\Big(\int_{\partial\Omega}b^{1/r}|g|^p\,dS\Big)^t
 \le C\|g\|_{L^p(\partial\Omega)}^\theta .
\]
Since $1/4\le b\le3/4$, we have $m_{\min}^r/4\le X\le3m_{\max}^r/4$.
Using $(1-z)_+\le (1-z^t)_+/\min\{1,t\}$ at $z=Y/X$, we obtain
\[
 (X-Y)_+\le\frac{X^{1-t}}{\min\{1,t\}}(X^t-Y^t)_+
 \le C\|g\|_{L^p(\partial\Omega)}^\theta .
\]

For $P_g$ in \eqref{def:boundary-measure}, set
\begin{equation}\label{def:boundary-variance}
 \bar b=\int_{\partial\Omega}b\,dP_g,\qquad
 \operatorname{Var}_{P_g}(b)=\int_{\partial\Omega}(b-\bar b)^2\,dP_g.
\end{equation}
Let $s=1/r>1$. Since $\int(b-\bar b)\,dP_g=0$, Taylor's formula gives
\begin{align*}
 \int b^s\,dP_g-\bar b^s
 &=\int\bigl[b^s-\bar b^s-s\bar b^{s-1}(b-\bar b)\bigr]\,dP_g
 \ge \frac{s(s-1)}{2}\min_{1/4\le t\le3/4}t^{s-2}
       \operatorname{Var}_{P_g}(b).
\end{align*}
We have $\bar b^s,\ \int b^s\,dP_g\in[4^{-s},(3/4)^s]$, where
$(t^{1/s})'\ge 1/[s(3/4)^{s-1}]$. The mean value theorem therefore gives
\begin{equation}\label{eq:variance-power-mean}
 \left(\int b^s\,dP_g\right)^{1/s}
 \ge\int b\,dP_g+c_s\operatorname{Var}_{P_g}(b),\qquad
 c_s=\frac{(s-1)\min_{1/4\le t\le3/4}t^{s-2}}{2(3/4)^{s-1}}.
\end{equation}
For $b=b_+$ and $b=b_-$, \eqref{eq:variance-power-mean} and
$X\le Y+C\|g\|_{L^p(\partial\Omega)}^\theta$ give
\[
 m^r\left(\int b\,dP_g+c_s\operatorname{Var}_{P_g}(b)\right)
 \le K^p\int_\Omega\beta b|\nabla v|^p\,dx+C\|g\|_{L^p(\partial\Omega)}^\theta .
\]
Add the estimates for $b_+$ and $b_-$. Using $b_++b_-=1$ and
$\operatorname{Var}_{P_g}(b_\pm)=\tfrac1{16}\operatorname{Var}_{P_g}(x_j)$, we get
\[
 m^r\left(1+\frac{c_s}{8}\operatorname{Var}_{P_g}(x_j)\right)
 \le K^p\int_\Omega\beta|\nabla v|^p\,dx+C\|g\|_{L^p(\partial\Omega)}^\theta .
\]
Take the average over $j=1,\ldots,n$. For $\bar x$ in \eqref{def:boundary-measure}, we have
\[
 \sum_{j=1}^n\operatorname{Var}_{P_g}(x_j)
 =\int_{\partial\Omega}\sum_{j=1}^n(x_j-\bar x_j)^2\,dP_g(x)
 =\int_{\partial\Omega}|x-\bar x|^2\,dP_g(x).
\]
This gives \eqref{vargen} with $c=c_s/(8n)$.
\end{proof}

\subsection{\texorpdfstring{Sufficiency for $\theta\le p$}{Sufficiency for powers at most p}}\label{smallpowers}
For fixed $\omega\in\mathbb S^{n-1}$, write $w(\rho)=u(\rho\omega)$.
We estimate the integral of $|w|^p$ with weight $\beta\rho^{n-1-p}$
in terms of $w(1)$ and $w'$.

\begin{lemma}\label{lem:radial-estimate}
Fix $1<p<n$, $\max\{2-p,0\}<\gamma<1$ and $C_*>0$.
Let $0\le a\le1$, $0\le A\le C_*a^\gamma$ and $\tau\ge2$. Set
\begin{equation}\label{def:radial-weights}
 \beta(\rho)=e^{-\tau(1-\rho^2)},\qquad W=1-(1-a/2)\beta .
\end{equation}
There exists $C=C(n,p,\gamma,C_*)$ such that every $w\in C^1([0,1])$ satisfies
\begin{equation}\label{eq:weighted-radial-estimate}
 A\int_0^1 \beta \rho^{n-1-p}|w(\rho)|^p\,d\rho
 \le C |w(1)|^p+
 \frac{C}{\tau}\int_0^1 W \rho^{n-1}|w'(\rho)|^p\,d\rho .
\end{equation}
\end{lemma}
\begin{proof}
If $a=0$, then $A=0$ and \eqref{eq:weighted-radial-estimate} holds because its left-hand side is zero.
For $a>0$ and $W$ in \eqref{def:radial-weights}, write
$D=\int_0^1 W\rho^{n-1}|w'|^p\,d\rho$. Since $W\ge a/2$ and
$W\ge1-\beta\ge c(1-\rho)$, we have
\[
 W=W^\gamma W^{1-\gamma}\ge c a^\gamma(1-\rho)^{1-\gamma}.
\]
Since $(1-\gamma)/(p-1)<1$, the function
$(1-\rho)^{-(1-\gamma)/(p-1)}$ is integrable on $[1/2,1]$.
Using $Aa^{-\gamma}\le C_*$, we obtain
\begin{equation}\label{eq:radial-weight-integral}
 A\left(\int_{1/2}^1 W^{-1/(p-1)}\,d\rho\right)^{p-1}
 \le C A a^{-\gamma}
 \left(\int_{1/2}^1(1-\rho)^{-(1-\gamma)/(p-1)}\,d\rho\right)^{p-1}
 \le C.
\end{equation}
For $1/2\le\rho\le1$, the fundamental theorem of calculus and H\"older's inequality give
\[
 |w(\rho)-w(1)|^p
 \le\left(\int_\rho^1 |w'(s)|\,ds\right)^p
 \le\left(\int_\rho^1 W(s)|w'(s)|^p\,ds\right)
    \left(\int_\rho^1 W(s)^{-1/(p-1)}\,ds\right)^{p-1}.
\]
Since $s\ge1/2$ on $[\rho,1]$, we have
\[
 \int_\rho^1 W(s)|w'(s)|^p\,ds
 \le 2^{n-1}\int_\rho^1 W(s)s^{n-1}|w'(s)|^p\,ds
 \le 2^{n-1}D.
\]
Thus \eqref{eq:radial-weight-integral} gives
$A|w(\rho)-w(1)|^p\le CD$. Since $A\le C_*$, we obtain
\begin{equation}\label{eq:radial-supremum}
 \begin{aligned}
 A\sup_{1/2\le\rho\le1}|w(\rho)|^p
 &\le 2^{p-1}\left(A|w(1)|^p+
     \sup_{1/2\le\rho\le1}A|w(\rho)-w(1)|^p\right)\\
 &\le C(|w(1)|^p+D).
 \end{aligned}
\end{equation}
Since $1-\rho^2\ge1-\rho$ on $[1/2,1]$, we have
\[
 \int_{1/2}^1\beta\,d\rho\le\int_{1/2}^1 e^{-\tau(1-\rho)}\,d\rho
 =\frac{1-e^{-\tau/2}}{\tau}\le\frac1{\tau}.
\]
Set $I=\int_0^{1/2}\rho^{n-1-p}|w|^p\,d\rho$. Since $n>p$, we have
$\rho^{n-p}|w(\rho)|^p\le\rho^{n-p}\|w\|_\infty^p\to0$ as $\rho\downarrow0$.
Integrating by parts and using $\bigl|(|w|^p)'\bigr|\le p|w|^{p-1}|w'|$, we get
\begin{align*}
 (n-p)I
 &=2^{p-n}|w(1/2)|^p-\int_0^{1/2}\rho^{n-p}(|w|^p)'\,d\rho\\
 &\le 2^{p-n}|w(1/2)|^p
 +p\int_0^{1/2}(\rho^{n-1-p}|w|^p)^{1-1/p}
                (\rho^{n-1}|w'|^p)^{1/p}\,d\rho .
\end{align*}
On $[0,1/2]$, $\beta\le e^{-3\tau/4}$ and $W\ge1-\beta\ge1-e^{-3/2}>0$.
By H\"older's inequality, we obtain
\begin{align*}
 (n-p)I
 &\le 2^{p-n}|w(1/2)|^p
 +p I^{1-1/p}\left(\int_0^{1/2}\rho^{n-1}|w'|^p\,d\rho\right)^{1/p}\\
 &\le 2^{p-n}|w(1/2)|^p+C I^{1-1/p}D^{1/p}.
\end{align*}
Young's inequality with exponents $p/(p-1)$ and $p$ gives
\[
 C I^{1-1/p}D^{1/p}\le \frac{n-p}{2}I+C'D,
 \qquad
 \frac{n-p}{2}I\le 2^{p-n}|w(1/2)|^p+C'D.
\]
Multiply by $2A/(n-p)$. By \eqref{eq:radial-supremum} and $A\le C_*$, we obtain
\[
 AI\le C A|w(1/2)|^p+C AD
 \le C A\sup_{1/2\le\rho\le1}|w(\rho)|^p+C C_*D
 \le C\bigl(|w(1)|^p+D\bigr).
\]
Using $\beta\le e^{-3\tau/4}$ on $[0,1/2]$ and
$\int_{1/2}^1\beta\,d\rho\le 1/\tau$, we obtain
\begin{align*}
 A\int_0^{1/2}\beta\rho^{n-1-p}|w|^p\,d\rho
 &\le e^{-3\tau/4}AI\le C e^{-3\tau/4}(|w(1)|^p+D),\\
 A\int_{1/2}^1\beta\rho^{n-1-p}|w|^p\,d\rho
 &\le C A\sup_{[1/2,1]}|w|^p\int_{1/2}^1\beta\,d\rho
 \le \frac C\tau(|w(1)|^p+D).
\end{align*}
Since $e^{-3\tau/4}\le C/\tau$ for $\tau\ge2$, the sum satisfies
\begin{align*}
 A\int_0^1\beta\rho^{n-1-p}|w|^p\,d\rho
 &\le C\bigl(e^{-3\tau/4}+\tau^{-1}\bigr)(|w(1)|^p+D)\\
 &\le \frac C\tau(|w(1)|^p+D)
 \le C|w(1)|^p+\frac C\tau D,
\end{align*}
which is \eqref{eq:weighted-radial-estimate}.
\end{proof}

Let $\xi_1,\ldots,\xi_N$ be the points in \eqref{eq:limiting-measures}.
Choose $0<r_1<r_2<1$ so that $2r_2<|\xi_i-\xi_j|$ for $i\ne j$, and set
\begin{equation}\label{def:cutoff-sets}
 V_i=\mathbb S^{n-1}\cap B_{r_1}(\xi_i),\quad
 U_i=\mathbb S^{n-1}\cap B_{r_2}(\xi_i)
 \qquad(1\le i\le N).
\end{equation}
Then $U_i\cap U_j=\varnothing$ for $i\ne j$.

For $\psi\in C^\infty(\mathbb S^{n-1})$, set $\psi(\rho\omega)=\psi(\omega)$
for $0<\rho\le1$ and $\omega\in\mathbb S^{n-1}$.
This extension has $\partial_\rho\psi=0$, so in polar coordinates we have
\begin{equation}\label{eq:radial-extension-gradient}
 \nabla\psi(\rho\omega)
 =\omega\,\partial_\rho\psi(\rho\omega)
   +\rho^{-1}\nabla_{\mathbb S^{n-1}}\psi(\omega)
 =\rho^{-1}\nabla_{\mathbb S^{n-1}}\psi(\omega).
\end{equation}

The factor $\rho^{-1}$ in \eqref{eq:radial-extension-gradient} gives
the weight $\rho^{n-1-p}$ in polar coordinates. Lemma~\ref{lem:radial-estimate}
thus controls the integral of $\beta|u\nabla\psi|^p$.

\begin{lemma}\label{lem:angular-localization}
Let $1<p<n$ and let $V_i,U_i$ be as in \eqref{def:cutoff-sets}.
There exist $\psi\in C^\infty(\mathbb S^{n-1})$, $0<c<1$,
and a radial function $\beta\in C^\infty(\overline{B^n})$ such that
\[
 0\le\psi\le1,\qquad \psi|_{\bigcup_i V_i}=0,\qquad
 \psi|_{\mathbb S^{n-1}\setminus\bigcup_i U_i}=1,\qquad
 0<\beta\le1,\qquad \beta|_{\mathbb S^{n-1}}=1.
\]
Set
\begin{equation}\label{def:eta}
 \eta_i(\rho\omega)=\mathbf 1_{U_i}(\omega)(1-\psi(\omega)^p)
 \quad(1\le i\le N),\qquad \eta_0(\rho\omega)=c\psi(\omega).
\end{equation}
For every $u\in W^{1,p}(B^n)$ with trace $f$,
$\eta_i u\in W^{1,p}(B^n)$ for $i=0,\ldots,N$, and we have
\begin{equation}\label{eq:angular-localization}
 \sum_{i=0}^N\int_{B^n}\beta|\nabla(\eta_i u)|^p\,dx
 \leq \int_{B^n}|\nabla u|^p\,dx+C\int_{\mathbb S^{n-1}}|f|^p\,dS ,
\end{equation}
where $C<\infty$ is independent of $u$.

\end{lemma}

\begin{proof}
For $V_i,U_i$ in \eqref{def:cutoff-sets}, choose $\zeta\in C^\infty(\mathbb S^{n-1})$ with $0\le\zeta\le1$,
$\zeta|_{\bigcup_i V_i}=0$ and
$\operatorname{supp}(1-\zeta)\Subset\bigcup_i U_i$. Fix an integer $j\ge2$ with $\gamma=1-1/j>\max(2-p,0)$ and put
\[
 \psi=\zeta^j,\qquad a=\psi^p,\qquad A=|\nabla_{\mathbb S^{n-1}}\psi|^p .
\]
Differentiating $\psi=\zeta^j$ gives $A=j^p a^\gamma|\nabla_{\mathbb S^{n-1}}\zeta|^p
\le j^p\|\nabla_{\mathbb S^{n-1}}\zeta\|_\infty^p a^\gamma$.

Since $\operatorname{supp}(1-\zeta)\Subset\bigcup_i U_i$ and the $U_i$
are disjoint, $1-\psi^p$ vanishes near every $\partial U_i$.
Hence each $\eta_i$ is $C^1$ across $\partial U_i$ on the sphere.

We first consider \(u\in C^\infty(\overline{B^n})\).
By \eqref{eq:radial-extension-gradient}, we have $|\nabla\psi(\rho\omega)|^p=\rho^{-p}A(\omega)$.
If $\psi=0$, then $\nabla\psi=0$ since $\psi\ge0$.
Thus we have $a=\psi^p=0$, $\nabla a=0$, and $\nabla((1-a)u)=\nabla u$.

If $\psi\ne0$, then $a=\psi^p>0$ and the product rule gives
\[
 \nabla((1-a)u)=(1-a)\nabla u+a\left(-p u\frac{\nabla\psi}{\psi}\right).
\]
Since $0<a\le1$, convexity of $v\mapsto|v|^p$ gives
\begin{equation}\label{eq:one-minus-a-gradient}
 |\nabla((1-a)u)|^p
 \leq (1-a)|\nabla u|^p+p^p|u|^p|\nabla\psi|^p .
\end{equation}
At $\psi=0$ both sides equal $|\nabla u|^p$.
For $\eta_0=c\psi$, the product rule gives
\begin{equation}\label{eq:eta-zero-gradient}
 |\nabla(\eta_0u)|^p\le
 2^{p-1}c^p\bigl(a|\nabla u|^p+|u|^p|\nabla\psi|^p\bigr).
\end{equation}
Since $\sum_{i=1}^N\eta_i=1-a$ and the supports are disjoint,
\[
 \sum_{i=1}^N|\nabla(\eta_i u)|^p=|\nabla((1-a)u)|^p.
\]
Choose $c$ so that $2^{p-1}c^p\le 1/2$.
Adding \eqref{eq:one-minus-a-gradient} and \eqref{eq:eta-zero-gradient}
gives 
\begin{equation}\label{eq:angular-pointwise}
 \sum_{i=0}^N|\nabla(\eta_i u)|^p
 \leq (1-a/2)|\nabla u|^p+C_0 A \rho^{-p}|u|^p ,
\end{equation}
since $(1-a)+2^{p-1}c^p a\le 1-a/2$.
To estimate the term $A\rho^{-p}|u|^p$, apply
\eqref{eq:weighted-radial-estimate} to $w(\rho)=u(\rho\omega)$ at fixed $\omega$.
Here $w(1)=f(\omega)$ and $w'(\rho)=\nabla u(\rho\omega)\cdot\omega$.
Substituting these expressions and the weights from \eqref{def:radial-weights} gives
\[
 A(\omega)\int_0^1\beta(\rho)\rho^{n-1-p}|u(\rho\omega)|^p\,d\rho
 \le C|f(\omega)|^p+
 \frac C\tau\int_0^1 W\rho^{n-1}|\partial_\rho u(\rho\omega)|^p\,d\rho .
\]
The constant $C$ is independent of $\omega$ and $\tau\ge2$. Integration over
$\mathbb S^{n-1}$ with $dx=\rho^{n-1}\,d\rho\,dS(\omega)$ gives
\[
 \int_{B^n}\beta A\rho^{-p}|u|^p\,dx
 \le C\|f\|_p^p+\frac C\tau\int_{B^n}W|\partial_\rho u|^p\,dx .
\]
Choose $\tau\ge\max\{2,C_0C\}$, so that $(C_0C/\tau)W\le W$.
Integrating \eqref{eq:angular-pointwise} with weight $\beta$ and using
$|\partial_\rho u|\le|\nabla u|$ and $\beta(1-a/2)+W=1$, we obtain
\begin{align*}
 \sum_{i=0}^N\int_{B^n}\beta|\nabla(\eta_i u)|^p\,dx
 &\le \int_{B^n}\bigl[\beta(1-a/2)|\nabla u|^p+
 W|\partial_\rho u|^p\bigr]\,dx+C\|f\|_p^p\\
 &\le \int_{B^n}|\nabla u|^p\,dx+C\|f\|_p^p .
\end{align*}

Away from the origin, $\nabla(\eta_i u)=\eta_i\nabla u+u\nabla\eta_i$.
Since $u\in C^\infty(\overline{B^n})$, $|\eta_i|\le1$,
$|\nabla\eta_i(x)|\le C/|x|$ and $\int_0^1\rho^{n-1-p}\,d\rho<\infty$, we have \( \eta_i\nabla u+u\nabla\eta_i\in L^p(B^n;\mathbb R^n).\)
To identify the weak derivative at the origin as well, integrate by parts on
$D_\epsilon=B^n\setminus\overline{B_\epsilon(0)}$, $0<\epsilon<1$.
Its outward unit normal is
\[
 \nu(x)=
 \begin{cases}
 x, & |x|=1,\\
 -x/\epsilon, & |x|=\epsilon.
 \end{cases}
\]
For $\varphi\in C_c^\infty(B^n)$ the outer boundary term vanishes, leaving,
for $1\le j\le n$,
\begin{align*}
 \int_{D_\epsilon}\eta_i u\,\partial_j\varphi\,dx
 &=-\int_{D_\epsilon}(\eta_i\partial_j u+u\partial_j\eta_i)\varphi\,dx
   -\int_{|x|=\epsilon}\eta_i u\varphi\,\frac{x_j}{\epsilon}\,dS .
\end{align*}
The inner boundary term tends to zero because $|\eta_i|\le1$ and
\[
 \left|\int_{|x|=\epsilon}\eta_i u\varphi\,\frac{x_j}{\epsilon}\,dS\right|
 \le \|u\varphi\|_\infty|\mathbb S^{n-1}|\epsilon^{n-1}
 \xrightarrow{\epsilon\downarrow0}0.
\]
Both integrands are integrable on $B^n$. Letting $\epsilon\downarrow0$ gives
\[
 \int_{B^n}\eta_i u\,\partial_j\varphi\,dx
 =-\int_{B^n}(\eta_i\partial_j u+u\partial_j\eta_i)\varphi\,dx .
\]
Hence $\eta_i u\in W^{1,p}(B^n)$ with weak gradient $\eta_i\nabla u+u\nabla\eta_i$.

For $u\in W^{1,p}(B^n)$, choose $u_j\in C^\infty(\overline{B^n})$ with
$u_j\to u$ in $W^{1,p}(B^n)$. Their traces $f_j=\operatorname{Tr}u_j$
converge to $f$ in $L^p(\mathbb S^{n-1})$. The estimate just proved for
smooth functions applies in particular to $u_j-u_\ell$.
Since $\min_{\overline{B^n}}\beta>0$ and $|\eta_i|\le1$, as $j,\ell\to\infty$ we have
\[
 \sum_{i=0}^N\|\eta_i(u_j-u_\ell)\|_{W^{1,p}(B^n)}^p
 \le C\bigl(\|u_j-u_\ell\|_{W^{1,p}(B^n)}^p+\|f_j-f_\ell\|_p^p\bigr)
 \to0.
\]
Thus, for each $i=0,\ldots,N$, $(\eta_i u_j)_j$ is a Cauchy sequence in
$W^{1,p}(B^n)$. By completeness it converges in $W^{1,p}(B^n)$, and
its limit is $\eta_i u$ since $|\eta_i|\le1$ and
\[
 \|\eta_i u_j-\eta_i u\|_{L^p(B^n)}
 \le \|u_j-u\|_{L^p(B^n)}\xrightarrow{j\to\infty}0.
\]
Since $\eta_i u_j$ is continuous near $\mathbb S^{n-1}$, we have
$\operatorname{Tr}(\eta_i u_j)=\eta_i f_j$. By continuity of the trace, we obtain
\[
 \|\operatorname{Tr}(\eta_i u)-\eta_i f\|_p
 \le C\|\eta_i u-\eta_i u_j\|_{W^{1,p}(B^n)}+\|f_j-f\|_p
 \xrightarrow{j\to\infty}0.
\]
Letting $j\to\infty$ gives
\eqref{eq:angular-localization}.
\end{proof}

We apply \eqref{vargen} to $\eta_i u_k$ for $1\le i\le N$.
Here the restriction $\theta\le p$ ensures that the term $C\|f_k\|_p^p$
in \eqref{eq:angular-localization} is bounded by $CF_k^\theta$ for large $k$.

\begin{claim}\label{claim:small-powers}
If $\theta\in\mathcal I_{n,p}$ from \eqref{def:range} and $\theta\le p$, $(u_k)$ from \eqref{badpower} satisfies
\eqref{eq:sufficient-lower}.
\end{claim}

\begin{proof}
We use Proposition~\ref{variance}, Lemma~\ref{lem:angular-localization},
the cutoffs in \eqref{def:eta} on the sets in \eqref{def:cutoff-sets}, and
$m_i,z_i,\delta_i,L$ from \eqref{def:local}. Write $F=F_k$ as in \eqref{def:seq}
and $r=p/q$ as in \eqref{def:trace}.
Take $d\nu_i=\eta_i^q|f|^q dS$ and $m_0=\|\eta_0 f\|_q^q$.
By \eqref{eq:limiting-measures}, as $k\to\infty$, $\nu_i$
converges weakly to $N^{-1}\delta_{\xi_i}$, $m_i\to1/N$ and $\sum_i\delta_i\to0$. Put
$E=\mathbb S^{n-1}\setminus\bigcup_i V_i$ and
$b=\int_E|f|^q\,dS=o(1)$. Since $\sum_{i=1}^N\eta_i^q=(1-\psi^p)^q$,
Bernoulli's inequality and H\"older's inequality give
\begin{equation}\label{eq:exterior-integral}
 L\le q\int_E\psi^p|f|^q\,dS
 \le q c^{-p}m_0^r b^{1-r}=o(1)m_0^r .
\end{equation}
Since $m_i\to1/N$ for $1\le i\le N$, for all large $k$ we have
\[
 \frac1{2N}\le \int_{\mathbb S^{n-1}}|\eta_i f|^q\,dS=m_i\le\frac2N
 \qquad(1\le i\le N).
\]
For $1\le i\le N$, apply \eqref{vargen} to $\eta_i u$ with
$m_{\min}=1/(2N)$, $m_{\max}=2/N$ and $\beta$ from Lemma~\ref{lem:angular-localization}.
These choices give the same constants for all $i$ and all sufficiently large $k$.
By \eqref{def:local} and $|x|=1$ on $\mathbb S^{n-1}$, we have
\[
 \frac{1}{m_i}\int_{\mathbb S^{n-1}}|x-z_i|^2\,d\nu_i(x)
 =1-|z_i|^2=\delta_i.
\]
Write $c_1$ for the constant $c$ in \eqref{vargen}. Summing
\eqref{vargen} over $i=1,\ldots,N$ and using $\|\eta_i f\|_p\le F$, we obtain
\[
 \sum_{i=1}^N m_i^r(1+c_1\delta_i)
 \le K^p\sum_{i=1}^N\int_{B^n}\beta|\nabla(\eta_i u)|^p\,dx+CNF^\theta.
\]
For $i=0$, the trace inequality and the boundary Poincar\'e inequality on $B^n$ give
\[
 m_0^r\le C_0\bigl(\|\nabla(\eta_0u)\|_{L^p(B^n)}^p+\|\eta_0 f\|_p^p\bigr).
\]
Choose $c_0=K^p e^{-\tau}/C_0$, so that $c_0C_0=K^p e^{-\tau}\le K^p\beta$.
Multiplying by $c_0$ and using $\|\eta_0 f\|_p\le F$, we obtain
\[
 c_0 m_0^r\le K^p\int_{B^n}\beta|\nabla(\eta_0u)|^p\,dx+K^p e^{-\tau}F^p.
\]
Add the $i=0$ estimate to the sum above. Since $m_i^r\ge(2N)^{-r}$ for
$1\le i\le N$, take $c=\min\{c_1(2N)^{-r},c_0\}>0$. By
\eqref{eq:angular-localization} and $F^p\le F^\theta$ for $F\le1$ and $\theta\le p$, we obtain
\begin{equation}\label{eq:angular-energy}
 \begin{aligned}
 \sum_{i=1}^N m_i^r+c\sum_{i=1}^N\delta_i+c m_0^r
 &\le K^p\sum_{i=0}^N\int_{B^n}\beta|\nabla(\eta_i u)|^p\,dx
      +C(F^\theta+F^p)\\
 &\le K^p\int_{B^n}|\nabla u|^p\,dx+CF^\theta .
 \end{aligned}
\end{equation}
Here and below $\sum_i$ denotes the sum over $1\le i\le N$.
Combining \eqref{eq:local-powers} and \eqref{eq:angular-energy} gives
\begin{equation}\label{eq:angular-energy-lower}
 K^p\int_{B^n}|\nabla u|^p\,dx+CF^\theta
 \ge N^{1-r}+c(\sum_i\delta_i+m_0^r)-rN^{1-r}L-C(L+\sum_i\delta_i)^2 .
\end{equation}
By \eqref{eq:exterior-integral} and $\sum_i\delta_i\to0$, we have
$rN^{1-r}L+C(L+\sum_i\delta_i)^2=o(\sum_i\delta_i+m_0^r)$.
For large $k$, the term $c(\sum_i\delta_i+m_0^r)$ in
\eqref{eq:angular-energy-lower} therefore absorbs both negative terms, proving
\eqref{eq:sufficient-lower}.
\end{proof}

\subsection{\texorpdfstring{Sufficiency for $\theta>p$}{Sufficiency for powers above p}}
\label{large}
Let $\Omega_1,\ldots,\Omega_N\subset B^n$ be disjoint smooth domains.
For $u\in W^{1,p}(B^n)$, we compare its trace $f$ on $\mathbb S^{n-1}$
from \eqref{def:trace} with its trace $f_i$ on each $\partial\Omega_i$. Set
\begin{equation}\label{def:exterior-energy}
 G=B^n\setminus\bigcup_{j=1}^N\overline\Omega_j,\qquad T=\int_G|\nabla u|^p\,dx,\qquad
 f_i=\operatorname{Tr}_{\partial\Omega_i}(u|_{\Omega_i}).
\end{equation}
Suppose $\partial\Omega_i\cap\mathbb S^{n-1}=\overline V_i$.
Near $\overline V_i$, write $\partial\Omega_i$ as the graph
$x=(1-h_i(\omega))\omega$, where $h_i$ is smooth on an open set
$\mathcal U_i\supset\overline V_i$ and $0\le h_i<1/2$. Assume
\begin{equation}\label{def:graph-neighborhood}
 \{(1-t)\omega\mathrel{\mid}\omega\in\mathcal U_i,\ 0<t<h_i(\omega)\}\subset G .
\end{equation}
For $\omega\in\mathcal U_i$, set $g_i(\omega)=f_i((1-h_i(\omega))\omega)$.
Fix $\chi\in C_c^\infty(\mathcal U_i)$ with $\chi=1$ on a
neighborhood of $\overline V_i$ in $\mathbb S^{n-1}$.

The traces $f$ and $g_i$ agree on $V_i$. Near $\partial V_i$, we
estimate their difference using only the integral of $|\nabla u|^p$ over $G$.

\begin{lemma}\label{lem:jump}
Let $1<p<n$, with $q$ as in \eqref{half}. Under
\eqref{def:graph-neighborhood}, there exists $C<\infty$ such that
\begin{equation}\label{jump}
 \|\chi(f-g_i)\|_{L^q(\mathbb S^{n-1})}^p
 \le C\int_G|\nabla u|^p\,dx=CT
 \qquad\bigl(u\in W^{1,p}(B^n)\bigr).
\end{equation}

\end{lemma}
\begin{proof}
For $u\in C^\infty(\overline{B^n})$, write
$U(\omega,t)=u((1-t)\omega)$ and $h=h_i(\omega)$. For
$D(\omega,t)=U(\omega,t)-U(\omega,h-t)$,
\[
 D(\omega,0)=U(\omega,0)-U(\omega,h)=f(\omega)-g_i(\omega),
 \qquad D(\omega,h/2)=0.
\]
Thus the function
\begin{equation}\label{eq:reflected-function}
 w((1-t)\omega)=
 \begin{cases}
 \chi(\omega)D(\omega,t),&\omega\in\mathcal U_i,\quad 0<t<h/2,\\
 0,&\text{elsewhere in }B^n
 \end{cases}
\end{equation}
has trace $\chi(f-g_i)$. Since $\chi D$ vanishes at $t=h/2$ and $\chi$ has
compact support in $\mathcal U_i$, the weak gradient of $w$ is zero outside
this region and is given inside it by
\[
 \nabla w((1-t)\omega)
 =\frac{\nabla_{\mathbb S^{n-1}}(\chi D)}{1-t}
  -\partial_t(\chi D)\,\omega .
\]
Let $R(\omega,t)=(\omega,h_i(\omega)-t)$ and
$\nabla_{\omega,t}=(\nabla_{\mathbb S^{n-1}},\partial_t)$.
On $\operatorname{supp}\chi$, the derivatives of $h_i$ are bounded.
The chain rule and H\"older's inequality therefore give, for $0<t<h/2$,
\begin{align*}
 |\nabla_{\omega,t}(\chi D)|
 &\le C\bigl(|D|+|\nabla_{\omega,t}U|+|\nabla_{\omega,t}U|\circ R\bigr),\\
 |D(\omega,t)|^p
 &=\left|\int_t^{h-t}\partial_s U(\omega,s)\,ds\right|^p
 \le h^{p-1}\int_0^h|\partial_s U(\omega,s)|^p\,ds .
\end{align*}
Fix $\omega$ and integrate $(|\nabla_{\omega,t}U|\circ R)^p$ in $t$.
Since $R(\omega,t)=(\omega,h-t)$, the substitution $s=h-t$ gives
\[
 \int_0^{h/2} (|\nabla_{\omega,t}U|^p\circ R)(\omega,t)\,dt
 =\int_{h/2}^{h}|\nabla_{\omega,s}U(\omega,s)|^p\,ds .
\]
Since $dx=(1-t)^{n-1}\,dt\,dS(\omega)$ and $1/2<1-t<1$,
\eqref{def:graph-neighborhood} gives
\[
 \|w\|_{W^{1,p}(B^n)}^p
 \le C\int_{\mathcal U_i}\int_0^{h(\omega)}
 |\nabla_{\omega,t}U|^p\,dt\,dS(\omega)
 \le C\int_G|\nabla u|^p\,dx=CT .
\]
By the trace theorem, $\|\chi(f-g_i)\|_q^p=\|\operatorname{Tr}w\|_q^p
\le C\|w\|_{W^{1,p}(B^n)}^p\le CT$.

For $u\in W^{1,p}(B^n)$, choose $u_j\in C^\infty(\overline{B^n})$ such that
$u_j\to u$ in $W^{1,p}(B^n)$ as $j\to\infty$. By the trace theorem on
$B^n$ and $\Omega_i$, we have
\[
 f_j:=u_j|_{\partial B^n}\to f \quad\text{in }L^q(\partial B^n),\qquad
 f_{i,j}:=u_j|_{\partial\Omega_i}\to f_i \quad\text{in }L^q(\partial\Omega_i).
\]
Set $\Phi_i(\omega)=(1-h_i(\omega))\omega$ and $g_{i,j}=f_{i,j}\circ\Phi_i$.
Since the surface Jacobian of $\Phi_i$ satisfies
$J_{\Phi_i}\ge(1-h_i)^{n-1}\ge 2^{1-n}$, we obtain
$\|\chi(g_{i,j}-g_i)\|_q\le C\|f_{i,j}-f_i\|_{L^q(\partial\Omega_i)}\to0$.
Applying the estimate for smooth functions to $u_j$ and using
$\nabla u_j\to\nabla u$ in $L^p(G)$, we obtain \eqref{jump}:
\[
 \|\chi(f-g_i)\|_q^p
 =\lim_{j\to\infty}\|\chi(f_j-g_{i,j})\|_q^p
 \le C\lim_{j\to\infty}\int_G|\nabla u_j|^p\,dx
 =C\int_G|\nabla u|^p\,dx .
\]
\end{proof}

For $\xi_i$ as in \eqref{eq:limiting-measures}, choose $0<r_1<r_2<1/2$ and set
\begin{equation}\label{def:comparison-sets}
 V_i=\mathbb S^{n-1}\cap B_{r_1}(\xi_i),\qquad
 W_i=\mathbb S^{n-1}\cap B_{r_2}(\xi_i)
 \qquad (1\le i\le N).
\end{equation}
Choose $r_2$ small enough that $\overline W_i\cap\overline W_j=\varnothing$
for $i\ne j$ and $O:=\mathbb S^{n-1}\setminus\bigcup_{i=1}^N\overline W_i\ne\varnothing$.

Lemma~\ref{lem:jump} compares the traces near each $\overline V_i$.
We now choose the domains $\Omega_i$ so that we can also estimate the
traces on the rest of $\partial\Omega_i$ and $\mathbb S^{n-1}$.

\begin{proposition}\label{contact}
Let $1<p<n$ and $q=p(n-1)/(n-p)$. For $V_i$ and $W_i$ as in \eqref{def:comparison-sets},
there exist smooth domains $\Omega_i\subset\{(1-t)\omega\mid\omega\in W_i,\ 0<t<r_2\}$
with $\partial\Omega_i\cap\mathbb S^{n-1}=\overline V_i$ such that
$G=B^n\setminus\bigcup_i\overline\Omega_i$ is connected and
$\xi_i\notin\overline G$ for every $i$.
For these domains, let $u\in W^{1,p}(B^n)$ and use $f_i,T$ from
\eqref{def:exterior-energy}. Set $F=\|f\|_p$ and
\begin{equation}\label{def:region-integrals}
 a_i=\int_{\partial\Omega_i\setminus\overline V_i}|f_i|^q\,dS,\qquad
 a=\sum_i a_i ,
\end{equation}
\begin{equation}\label{def:outside}
 L=\int_{\mathbb S^{n-1}\setminus\bigcup_i V_i}|f|^q\,dS .
\end{equation}
For $0<\varepsilon<1$, we have
\begin{align}
 \sum_i\|f_i\|_{L^p(\partial\Omega_i)}^p
 &\le C(F^p+T),\label{outerlp}\\
 L&\le (1+\varepsilon)a+C_\varepsilon(F^q+T^{q/p}).\label{outerlq}
\end{align}
Here $C$ depends on $n,p$ and the domains, and $C_\varepsilon$
may also depend on $\varepsilon$.
\end{proposition}
\begin{proof}
\textbf{Step 1. Construction of the domains.}
We construct smooth domains
$\Omega_i\subseteq\{(1-t)\omega\mid\omega\in W_i,\ 0<t<r_2\}$.
Near $\overline V_i$, the boundary facing the sphere is parametrized by
$\omega\mapsto(1-h_i(\omega))\omega$, where
\[
 \partial\Omega_i\cap\mathbb S^{n-1}=\overline V_i,\qquad
 h_i\ge0,\qquad h_i^{-1}(0)=\overline V_i .
\]
With $s=|\omega-\xi_i|$, take $h_i$ smooth and nondecreasing in $s$, with $h_i|_{[0,r_1]}=0$, $0<h_i<r_2$ on $(r_1,r_2)$
and $h_i=r_2/8$ near $s=r_2$.
Choose $r_1<s_0<r_2$ so that $h_i=r_2/8$ on $[s_0,r_2]$.
Take a smooth $\chi$ with $\chi=0$ on $[0,s_0]$, $\chi'(s)>0$ for
$s>s_0$, and $\chi(r_2)=(7r_2/16)^2$. Set
\begin{equation}\label{def:comparison-domains}
 \Omega_i=\{(1-t)\omega\mathrel{\mid}s<r_2,\ (t-h_i(s))(r_2-t)>\chi(s)\}.
\end{equation}
For $s\le s_0$, this is exactly $h_i(s)<t<r_2$.
Choose $\mathcal U_i=\{\omega\in\mathbb S^{n-1}\mid |\omega-\xi_i|<(r_1+s_0)/2\}$.
Then \eqref{def:graph-neighborhood} holds, and
$\Omega_i$ contains all points $(1-t)\omega$ with $|\omega-\xi_i|<r_1$
and $0<t<r_2$. In particular, $\xi_i\notin\overline G$.
For $s_0<s\le r_2$, we have $h_i(s)=r_2/8$, so \eqref{def:comparison-domains} gives
\[
 (1-t)\omega\in\partial\Omega_i
 \quad\Longleftrightarrow\quad (t-9r_2/16)^2+\chi(s)=(7r_2/16)^2.
\]
Since $\chi'(r_2)>0$, this equation defines $s$ as a smooth function of $t$
near $(r_2,9r_2/16)$. For each $\omega$ with $s_0<|\omega-\xi_i|<r_2$,
we have $(1-t)\omega\in\Omega_i$ if and only if
$|t-9r_2/16|<\sqrt{(7r_2/16)^2-\chi(s)}$.
For fixed $0<t<r_2$, differentiation gives
\[
 \partial_s\big[(t-h_i(s))(r_2-t)-\chi(s)\big]
 =-(r_2-t)h_i'(s)-\chi'(s)\le0,
\]
so each nonempty $s$-interval is $[0,r_i(t))$.

Let $x=(1-t)\omega\in G$. If $t\ge r_2$ or $\omega\notin\bigcup_j\overline W_j$,
then $[0,x]=\{\lambda x\mid 0\le\lambda\le1\}\subseteq G$.
Otherwise $\omega\in\overline W_i$ and $|\omega-\xi_i|>r_i(t)$.
Extend the shorter spherical arc from $\xi_i$ through $\omega$
to a point $\omega'$ just outside $\overline W_i$.
Since $\overline W_i\cap\overline W_j=\varnothing$ for $j\ne i$, we may choose
$\omega'$ so that $\gamma:=\widehat{\omega\omega'}$ satisfies
$\gamma\cap\overline W_j=\varnothing$ for all $j\ne i$.
For $\eta\in\gamma$, we have $|\eta-\xi_i|\ge|\omega-\xi_i|>r_i(t)$.
Thus, with $y=(1-t)\omega'$, the path
$(1-t)\gamma\cup[0,y]\subseteq G$ joins $x$ to $0$. Hence $G$ is connected.

\textbf{Step 2. The $L^p$ trace estimate.}
We first estimate the trace on the part of $\partial\Omega_i$ given by
\[
 \Gamma_i=\Phi_i(\mathcal U_i),\qquad
 \Phi_i(\omega)=(1-h_i(\omega))\omega.
\]
For $u\in C^\infty(\overline{B^n})$ and $\omega\in\mathcal U_i$,
\[
 g_i(\omega)-f(\omega)
 =u(\Phi_i(\omega))-u(\omega)
 =-\int_0^{h_i(\omega)}\nabla u((1-t)\omega)\cdot\omega\,dt .
\]
By H\"older's inequality,
\begin{equation}\label{eq:graph-Lp}
 |g_i(\omega)|^p\le C|f(\omega)|^p+
 C h_i(\omega)^{p-1}\int_0^{h_i(\omega)}
 |\nabla u((1-t)\omega)|^p\,dt .
\end{equation}
For $0<t<h_i(\omega)$, we have $(1-t)\omega\in G$ by
\eqref{def:graph-neighborhood} and $1-t>1/2$. Thus
\[
 \int_{\mathcal U_i}\int_0^{h_i(\omega)}
 |\nabla u((1-t)\omega)|^p\,dt\,dS(\omega)
 \le 2^{n-1}\int_G|\nabla u|^p\,dx=2^{n-1}T.
\]
The Jacobian $J_i$ of $\Phi_i$ is bounded, so integration of
\eqref{eq:graph-Lp} gives
\[
 \int_{\Gamma_i}|f_i|^p\,dS
 =\int_{\mathcal U_i}|g_i|^p J_i\,dS
 \le C\int_{\mathcal U_i}|g_i|^p\,dS\le C(F^p+T).
\]
For each $x\in\partial\Omega_i\setminus\Gamma_i$, choose $r_x>0$ so that
$B_{r_x}(x)\cap\bigl(\mathbb S^{n-1}\cup\bigcup_{j\ne i}\overline\Omega_j\bigr)=\varnothing$.
Since $\partial\Omega_i$ is smooth, we may take $r_x$ small enough that
$B_{r_x}(x)\setminus\overline\Omega_i$ is a Lipschitz domain in $G$.
By compactness, finitely many such balls $B_1,\ldots,B_m$ suffice. For
$D^{(j)}=B_j\setminus\overline\Omega_i$, we have
\[
 \partial\Omega_i\setminus\Gamma_i
 \subset \bigcup_{j=1}^m(B_j\cap\partial\Omega_i)
 \subset \bigcup_{j=1}^m(\partial D^{(j)}\cap\partial\Omega_i).
\]
Fix one of these domains $D=D^{(j)}$ and an open spherical ball $O_0\Subset O$ and
set $D_0=\{(1-t)\omega\mathrel{\mid}\omega\in O_0,\ 0<t<r_2/2\}$. The boundary Poincar\'e inequality on $D_0$ gives
\[
 \|u\|_{L^p(D_0)}\le C(\|f\|_{L^p(O_0)}+\|\nabla u\|_{L^p(D_0)})
 \le C(F+T^{1/p}).
\]
Since $G$ is open and connected, a path in $G$ joins a point of
$D_0$ to a point of $D$. Covering the curve by balls in $G$ gives a chain
$D_1,\ldots,D_{m-1}$
with $D_m=D$ and $D_{j-1}\cap D_j\ne\varnothing$ for $1\le j\le m$.
The Poincar\'e inequality on $D_j$ gives
\begin{equation}\label{eq:region-poincare}
 \|u\|_{L^p(D_j)}\le C\left(\|u\|_{L^p(D_{j-1}\cap D_j)}
                         +\|\nabla u\|_{L^p(D_j)}\right)
 \le C\left(\|u\|_{L^p(D_{j-1})}+T^{1/p}\right).
\end{equation}
Iterating \eqref{eq:region-poincare} and taking traces gives
$\|f_i\|_{L^p(\partial D\cap\partial\Omega_i)}\le C(F+T^{1/p})$,
hence \eqref{outerlp}.

\textbf{Step 3. The $L^q$ trace comparison.}
For compact $E\subset\mathbb S^{n-1}\setminus\bigcup_i\overline V_i$,
cover $E$ by the boundaries of finitely many Lipschitz domains $D\subset G$.
On each $D$, \eqref{eq:region-poincare} and the trace theorem give
$\|f\|_{L^q(E\cap\partial D)}\le C_D\|u\|_{W^{1,p}(D)}\le C_D(F+T^{1/p})$.
Summing the $q$-th powers gives
\begin{equation}\label{eq:outer-sphere-trace}
 \int_E |f|^q\,dS\le C_E(F^q+T^{q/p}).
\end{equation}

To prove \eqref{outerlq}, fix $\chi_i$ as in \eqref{jump}. The graph
$\omega\mapsto(1-h_i(\omega))\omega$ has Jacobian
\[
 J_i=(1-h_i)^{n-1}
 \sqrt{1+\frac{|\nabla_{\mathbb S^{n-1}}h_i|^2}{(1-h_i)^2}}.
\]
Since $J_i=1$ on $\overline V_i$, for $0<\varepsilon<1$ we can choose
disjoint open sets $O_i$ with
\[
 \overline V_i\subset O_i\subset\mathcal U_i\cap\{\chi_i=1\},\qquad
 J_i^{-1}\le\sqrt{1+\varepsilon}\quad\text{on }O_i.
\]
Set $E_i=O_i\setminus\overline V_i$. By \eqref{jump} and the definition of
$a_i$ in \eqref{def:region-integrals}, we obtain
\begin{align*}
 \int_{E_i}|f-g_i|^q\,dS
 &\le \|\chi_i(f-g_i)\|_q^q\le CT^{q/p},\\
 \int_{E_i}|g_i|^q\,dS
 &\le \sqrt{1+\varepsilon}\int_{E_i}|g_i|^qJ_i\,dS
 \le \sqrt{1+\varepsilon}\,a_i.
\end{align*}
Writing $f=g_i+(f-g_i)$, we obtain
\[
 \int_{E_i}|f|^q\,dS
 \le \sqrt{1+\varepsilon}\int_{E_i}|g_i|^q\,dS
    +C_\varepsilon\int_{E_i}|f-g_i|^q\,dS
 \le (1+\varepsilon)a_i+C_\varepsilon T^{q/p}.
\]
Set $E=\mathbb S^{n-1}\setminus\bigcup_i O_i$. Each
$\partial_{\mathbb S^{n-1}}V_i$ has measure zero, so by \eqref{eq:outer-sphere-trace}, we obtain
\[
 L=\sum_i\int_{E_i}|f|^q\,dS+\int_E|f|^q\,dS
 \le (1+\varepsilon)a+C_\varepsilon(F^q+T^{q/p}).
\]
By density and continuity of the traces on $\mathbb S^{n-1}$ and
$\partial\Omega_i$, \eqref{outerlp} and \eqref{outerlq} hold for all
$u\in W^{1,p}(B^n)$.
\end{proof}

For $\theta>p$, we apply \eqref{vargen} on each $\Omega_i$.
The estimate \eqref{outerlp} controls the $L^p$ norms of the traces,
while \eqref{outerlq} bounds $L$ in \eqref{eq:local-powers}.

\begin{claim}\label{claim:large-powers}
If $\theta\in\mathcal I_{n,p}$ from \eqref{def:range} and $\theta>p$, $(u_k)$ from \eqref{badpower} satisfies
\eqref{eq:sufficient-lower}.
\end{claim}

\begin{proof}
For $(u_k,f_k)$ in \eqref{badpower}, write $F=F_k$ as in \eqref{def:seq}.
Since $G$ in \eqref{def:exterior-energy} stays a positive distance from every
$\xi_i$, \eqref{eq:limiting-measures} gives
\[
 T=\int_G|\nabla u_k|^p\,dx\xrightarrow{k\to\infty}0.
\]
For $V_i$ in \eqref{def:comparison-sets}, $\xi_i\in V_i$ and
$\xi_j\notin\overline V_i$ for $j\ne i$. Thus \eqref{eq:limiting-measures} gives
$d\nu_i=\mathbf1_{V_i}|f_k|^q\,dS\rightharpoonup N^{-1}\delta_{\xi_i}$ as $k\to\infty$.
Since the $V_i$ are pairwise disjoint and $m_i=\int_{V_i}|f_k|^q\,dS$, we have
\[
 1=\|f_k\|_q^q
 =\sum_{i=1}^N\int_{V_i}|f_k|^q\,dS
 +\int_{\mathbb S^{n-1}\setminus\bigcup_i V_i}|f_k|^q\,dS
 =\sum_{i=1}^N m_i+L.
\]
As $k\to\infty$, \eqref{def:local} and \eqref{def:outside} give
\[
 m_i\to 1/N,\qquad z_i\to\xi_i,\qquad
 \delta_i=1-|z_i|^2\to0,\qquad L=1-\sum_i m_i\to0.
\]
For $\Omega_i$ in \eqref{def:comparison-domains}, set
$A_i=\partial\Omega_i\setminus\overline V_i$. Choose
$\zeta\in C^\infty(\overline{B^n})$ with $\zeta=1$ on $\bigcup_i A_i$
and $\zeta=0$ near each $\xi_i$. By \eqref{eq:limiting-measures}, we have
$\|\zeta\nabla u_k\|_{L^p(B^n)}\to0$. Since $u_k\to0$ in $L^p(B^n)$, we obtain
\[
 \|\zeta u_k\|_{W^{1,p}(B^n)}
 \le C\|u_k\|_{L^p(B^n)}+\|\zeta\nabla u_k\|_{L^p(B^n)}\xrightarrow{k\to\infty}0 .
\]
Since $\zeta=1$ on $A_i$, the trace inequality on $\Omega_i$ gives
\[
 a_i=\int_{A_i}|\zeta f_i|^q\,dS
 \le C\|\zeta u_k\|_{W^{1,p}(\Omega_i)}^q\xrightarrow{k\to\infty}0.
\]
Summing over $i$ gives $a=\sum_i a_i\to0$ as $k\to\infty$.
By smooth approximation and continuity of both trace maps, we have
\[
 f_i=f_k\quad\text{a.e. on }V_i,\qquad
 \int_{V_i}|f_i|^q\,dS=\int_{V_i}|f_k|^q\,dS=m_i .
\]
Since $\mathcal H^{n-1}(\partial_{\mathbb S^{n-1}}V_i)=0$, we have for each $i$
\[
 M_i=\int_{\partial\Omega_i}|f_i|^q\,dS=m_i+a_i\xrightarrow{k\to\infty}\frac1N,
\]
since $m_i\to1/N$ and $a_i\to0$ as $k\to\infty$.
For large $k$, set $dP_i=M_i^{-1}|f_i|^q\,dS$ as in \eqref{def:boundary-measure}
and write $\operatorname{Var}_{P_i}(x)=\sum_{j=1}^n\operatorname{Var}_{P_i}(x_j)$,
with each term defined by \eqref{def:boundary-variance}.
For $\xi_i\in V'_i\Subset V_i$ open,
$d_i=\operatorname{dist}(V'_i,A_i)>0$ and $\nu_i(V'_i)\to1/N$ as $k\to\infty$.
Integrating over $V_i^2$, $V'_i\times A_i$ and $A_i\times V'_i$ gives
\begin{equation}\label{eq:region-variance}\begin{aligned}
 M_i^2\operatorname{Var}_{P_i}(x)
 &=\tfrac12 M_i^2\iint |x-y|^2\,dP_i(x)dP_i(y)\\
 &\ge \tfrac12\iint_{V_i\times V_i}|x-y|^2\,d\nu_i(x)d\nu_i(y)
     +d_i^2\nu_i(V'_i)a_i\\
 &=m_i^2(1-|z_i|^2)+d_i^2\nu_i(V'_i)a_i
 \ge c(\delta_i+a_i),
\end{aligned}
\end{equation}
where $c$ is independent of $\varepsilon$. For large $k$,
$1/(2N)\le M_i\le2/N$. With $r=p/q$ from \eqref{def:trace}, the mean value theorem gives
\begin{equation}\label{eq:region-weight-expansion}
 M_i^r=m_i^r+(rN^{1-r}+o(1))a_i .
\end{equation}
Since $\theta/p>1$, \eqref{outerlp} gives
\[
 \sum_i\|f_i\|_{L^p(\partial\Omega_i)}^\theta
 \le\left(\sum_i\|f_i\|_{L^p(\partial\Omega_i)}^p\right)^{\theta/p}
 \le C(F^\theta+T^{\theta/p}).
\]
Sum \eqref{vargen} with $\beta=1$ and add $K^pT$.
By \eqref{eq:region-variance} and \eqref{eq:region-weight-expansion}, we obtain
\begin{equation}\label{eq:region-energy}\begin{aligned}
 &\sum_i m_i^r+(rN^{1-r}+o(1))\sum_i a_i+c\sum_i(\delta_i+a_i)+K^pT\\
 &\qquad\le K^p\int_{B^n}|\nabla u|^p dx+C(F^\theta+T^{\theta/p}).
\end{aligned}
\end{equation}
The linear terms give $rN^{1-r}(a-L)$ by \eqref{eq:local-powers}.
For fixed $\varepsilon$, \eqref{outerlq} yields
\begin{equation}\label{eq:region-integral-bounds}\begin{aligned}
 a-L&\ge-\varepsilon a-C_\varepsilon(F^q+T^{q/p}),\\
 (L+\sum_i\delta_i)^2&=o(1)(L+\sum_i\delta_i)
 \le o(1)(a+\sum_i\delta_i)+C_\varepsilon(F^q+T^{q/p}).
\end{aligned}
\end{equation}
Substituting \eqref{eq:local-powers} and \eqref{eq:region-integral-bounds}
into \eqref{eq:region-energy} gives, for fixed $\varepsilon$ and large $k$,
\begin{equation}\label{eq:region-energy-lower}
 K^p\int_{B^n}|\nabla u|^p\,dx
 \ge N^{1-r}+c_1(\sum_i\delta_i+a)+K^pT
 -C(F^\theta+T^{\theta/p})-C\varepsilon a
 -C_\varepsilon(F^q+T^{q/p}),
\end{equation}
where $c_1$ and $C$ are independent of $\varepsilon$.
First fix $0<\varepsilon<1$ with $C\varepsilon<c_1/2$.
Since $T\to0$ and $p<\theta\le q$ by \eqref{def:range}--\eqref{threshold2},
for all sufficiently large $k$ we have
\[
 CT^{\theta/p}+C_\varepsilon T^{q/p}\le \tfrac12 K^p T,\qquad
 F^q\le F^\theta\quad(F\le1).
\]
Thus \eqref{eq:region-energy-lower} gives \eqref{eq:sufficient-lower} for large $k$.
\end{proof}

\section{Proofs of the main results}\label{sec:main-proofs}

\begin{proof}[Proof of Theorem~\ref{allpowers}]
It suffices to verify \eqref{design} and \eqref{dual} for each pair $(\ell,N)$.
Under these hypotheses, part~(i) follows from Theorem~\ref{thm:coefficient},
and part~(ii) follows from Theorems~\ref{thm:necessary} and~\ref{thm:sufficient}.

We first prove \eqref{design}. Suppose $n\ge3$. For $\ell=1$, take $N=2$ and
$\{\xi_1,\xi_2\}=\{\pm e_1\}$. For $\ell=2$, take $N=n+1$ and
$\xi_1,\ldots,\xi_{n+1}\in\mathbb S^{n-1}$ with
$\xi_i\cdot\xi_j=-1/n$ for $i\ne j$.
These choices satisfy \eqref{design} by Hang and Wang~\cite{HW}.
For $\ell=3$, take $N=2n$ and $\{\xi_i\}_{i=1}^{2n}=\{\pm e_j\mathrel{\mid}1\le j\le n\}$.
Then \eqref{design} follows from Putterman~\cite[Theorem~5.1]{Putterman}.

For $n=2$, take the $N=\ell+1$ roots of unity as in \cite{HW}.
Every $H\in\mathcal P_\ell$ restricts to a trigonometric polynomial of degree
at most $\ell$ on $\mathbb S^1$. Thus \eqref{design} follows from
\[
 \frac1N\sum_{k=0}^{N-1}e^{2\pi ijk/N}
 =\frac1{2\pi}\int_0^{2\pi}e^{ijt}\,dt
 \qquad (j\in\mathbb Z,\ |j|\le\ell).
\]

We next verify \eqref{dual}. Suppose $n\ge3$. For $\ell=1$, take $P(t)=1+t$, since
$\xi_1\cdot\xi_2=-1$. For $\ell=2$, take $P(t)=(1+nt)^2$, since
$\xi_i\cdot\xi_j=-1/n$ for $i\ne j$. For $\ell=3$, take $P(t)=t^2(1+t)$,
since $\xi_i\cdot\xi_j\in\{-1,0\}$ for $i\ne j$.

For $n=2$ and $N=\ell+1$,  choose $\xi_{k+1}=e^{2\pi i k/N}$
for $k=0,\ldots,N-1$. Set
\[
 P(\cos t)=\left|\sum_{j=0}^{N-1}e^{ijt}\right|^2
 =N+2\sum_{j=1}^{N-1}(N-j)\cos(jt).
\]
This is a polynomial in $\cos t$ of degree $N-1=\ell$, with $P(1)=N^2$
and $P(\cos(2\pi k/N))=0$ for $1\le k<N$.

In every case, $\deg P\le\ell$, $P\ge0$ on $[-1,1]$, $P(1)>0$, and
$P(\xi_i\cdot\xi_j)=0$ for $i\ne j$. For every $e\in\mathbb S^{n-1}$,
choose $R\in O(n)$ with $R\xi_1=e$. The change of variables $x=Ry$ and \eqref{design} give
\[
 \frac1{|\mathbb S^{n-1}|}\int_{\mathbb S^{n-1}}P(e\cdot x)\,dS
 =\frac1{|\mathbb S^{n-1}|}\int_{\mathbb S^{n-1}}P(\xi_1\cdot x)\,dS
 =\frac1N\sum_{j=1}^N P(\xi_1\cdot\xi_j)=\frac{P(1)}N .
\]
This proves \eqref{dual}.
\end{proof}

\begin{proof}[Proof of Corollary~\ref{cor:natural}]
For $q$ in \eqref{half}, \eqref{def:KN} gives
\[
 K_N^p=N^{p/q-1}K^p=N^{-(p-1)/(n-1)}K^p .
\]
Thus \eqref{powers} reduces to \eqref{eq:natural}. By
Theorem~\ref{allpowers}, \eqref{eq:natural} holds precisely when $p\in\mathcal I_{n,p}$ from \eqref{def:range}.
By Jiang--Shu--Wang~\cite[Theorem~1.1]{JSW}, $p\in\mathcal I_{n,p}$
is equivalent to
$p\le2$ or $p>(n+1)/2$, which proves Corollary~\ref{cor:natural}.
\end{proof}

\paragraph{Acknowledgements.}
Yimei Li is supported by the National Natural Science Foundation of China
(Grant No.~12371200).

\begin{center}
\large\textsc{Declaration of AI use}
\end{center}
The author used ChatGPT to help find and check references, review mathematical
arguments, simplify proofs, verify algebraic calculations, and edit and typeset
the manuscript. The author takes full responsibility for the mathematical
results and all other content of this paper.

\bigskip
\noindent\begin{minipage}{\linewidth}
\small
\textbf{Yimei Li}\\
School of Mathematics and Statistics, Beijing Jiaotong University, Beijing 100044, China\\
E-mail: \href{mailto:liyimei@bjtu.edu.cn}{\nolinkurl{liyimei@bjtu.edu.cn}}
\end{minipage}

\begin{thebibliography}{99}
\bibitem{Biezuner} R. J. Biezuner, Best constants in Sobolev trace inequalities,
\emph{Nonlinear Anal.} \textbf{54} (2003), no.~3, 575--589.
\bibitem{CWW} X. Chen, W. Wei and N. Wu, Almost sharp Sobolev trace
inequalities in the unit ball under constraints, \emph{Adv. Math.}
\textbf{459} (2024), 110023, \href{https://doi.org/10.1016/j.aim.2024.110023}{doi:10.1016/j.aim.2024.110023}.
\bibitem{Escobar} J. F. Escobar, Sharp constant in a Sobolev trace inequality,
\emph{Indiana Univ. Math. J.} \textbf{37} (1988), no.~3, 687--698, \href{https://doi.org/10.1512/iumj.1988.37.37033}{doi:10.1512/iumj.1988.37.37033}.
\bibitem{FBSS} J. Fern\'andez Bonder, N. Saintier and A. Silva,
On the Sobolev trace theorem for variable exponent spaces in the critical range,
\emph{Ann. Mat. Pura Appl.} \textbf{193} (2014), 1607--1628,
\href{https://doi.org/10.1007/s10231-013-0346-6}{doi:10.1007/s10231-013-0346-6}.
\bibitem{FJWX} R. L. Frank, T. Jin, H.-Y. Wang and J. Xiong, Sharp Sobolev inequalities under first moment constraints, preprint, 2026, \href{https://arxiv.org/abs/2610.20001}{arXiv:2610.20001}.
\bibitem{HW} F. Hang and X. Wang, Improved Sobolev inequality under constraints,
\emph{Int. Math. Res. Not. IMRN} (2022), no.~14, 10822--10857, \href{https://doi.org/10.1093/imrn/rnab067}{doi:10.1093/imrn/rnab067}.
\bibitem{JSW} Q. Jiang, X. Shu and H.-Y. Wang, Optimal Sobolev Trace Inequalities on Manifolds with Boundary, preprint, 2026,
\href{https://arxiv.org/abs/2612.04999}{arXiv:2612.04999}.
\bibitem{LiZhu} Y. Y. Li and M. Zhu, Sharp Sobolev trace inequalities on Riemannian manifolds with boundaries, \emph{Comm. Pure Appl. Math.} \textbf{50} (1997), 449--487.
\bibitem{Li} Y. Li, A sharp Sobolev trace inequality in the unit ball, preprint, 2026, \href{https://arxiv.org/abs/2612.10882}{arXiv:2612.10882}.
\bibitem{Nazaret} B. Nazaret, Best constant in Sobolev trace inequalities on the half-space, \emph{Nonlinear Anal.} \textbf{65} (2006), 1977--1985, \href{https://doi.org/10.1016/j.na.2005.05.069}{doi:10.1016/j.na.2005.05.069}.
\bibitem{Putterman} E. Putterman, Cubature formulas and Sobolev inequalities, preprint, 2020,
\href{https://arxiv.org/abs/2012.08109}{arXiv:2012.08109}.
\bibitem{Seeley} R. T. Seeley, Spherical harmonics, \emph{Amer. Math. Monthly} \textbf{73} (1966), no.~4, part~2, 115--121, \href{https://doi.org/10.2307/2313760}{doi:10.2307/2313760}.
\bibitem{ZZconstraints} Y. Zhou and W. Zou, Improved Sobolev and Moser--Trudinger--Onofri inequalities under constraints: sharpness and quantitative remainders, preprint, 2026, \href{https://arxiv.org/abs/2610.26691v2}{arXiv:2610.26691v2}.
\end{thebibliography}
\end{document}